\documentclass[11pt]{amsart}

\usepackage[margin=1.15in]{geometry}
\usepackage[T1]{fontenc}
\usepackage{lmodern}
\usepackage{amssymb,mathtools}
\usepackage{tikz-cd}
\usepackage{microtype}
\usepackage{enumitem,etoolbox}
\usepackage{booktabs,tabularx,placeins,needspace}
\usepackage{xcolor}
\usepackage[colorlinks=true,linkcolor=blue!55!black,citecolor=green!35!black,urlcolor=blue!55!black,pagebackref=true]{hyperref}
\renewcommand*{\backref}[1]{}

\renewcommand*{\backrefalt}[4]{%
  \ifnum#1>0\relax
    \ensuremath{\uparrow}\,#2%
  \fi
}

\newtheorem{theorem}{Theorem}[section]
\newtheorem{proposition}[theorem]{Proposition}
\newtheorem{lemma}[theorem]{Lemma}
\newtheorem{corollary}[theorem]{Corollary}
\theoremstyle{definition}

\theoremstyle{remark}
\newtheorem{remark}{Remark}[section]
\numberwithin{equation}{section}

\newcommand{\C}{\mathbb C}
\newcommand{\R}{\mathbb R}
\newcommand{\PP}{\mathbf P}
\newcommand{\OO}{\mathcal O}
\newcommand{\Tot}{\operatorname{Tot}}
\newcommand{\Bl}{\operatorname{Bl}}
\newcommand{\ddc}{dd^c}

\newcommand{\Levi}{\mathcal L}
\newcommand{\barp}{\bar\partial}
\newcommand{\supp}{\operatorname{supp}}

\title[Regularity of plurisubharmonic exhaustions]{Regularity of
plurisubharmonic exhaustions and related problems}
\author[Zhijian Chen]{Zhijian Chen\textsuperscript{1}}
\address{\textsuperscript{1}Institute of Mathematics, Academy of Mathematics and Systems Science, Chinese Academy of Sciences, Beijing 100190, China}
\email{chenzhijian@amss.ac.cn}
\author[Bo Xiao]{Bo Xiao\textsuperscript{2}}
\address{\textsuperscript{2}School of Mathematical Sciences, University of Chinese Academy of Sciences, Beijing, China}
\email{xb1994@amss.ac.cn}
\date{\today}


\makeatletter
\patchcmd{\@starttoc}{\addvspace{32\p@\@plus14\p@}}{}{}%
  {\PackageError{psh-exhaustion}{Cannot adjust contents spacing}{}}
\makeatother
\begin{document}

\begin{abstract}
We construct Lelong-pseudoconvex but not weakly 1-complete threefolds, answering negatively Nakano's question. For normal complex surfaces we prove that an arbitrary psh exhaustion can be replaced by a smooth one. For total spaces of dual bundles, a regularity criterion is shown for psh exhaustions, alongside the seminegative converse due to Ohsawa.
We also generalize V\^{\i}j\^{\i}itu's holomorphic convexity criterion and give a higher-dimensional analogue of Ohsawa's criterion.
\end{abstract}
\maketitle
\tableofcontents

\section{Introduction to the main results and applications}\label{sec:intro}

A \emph{plurisubharmonic (psh) exhaustion} of a complex space $X$ is a
psh function $\rho:X\to[-\infty,\infty)$ such that
$\{\rho<c\}\Subset X$ for every $c\in\R$. We call $X$ \emph{weakly
$1$-complete}, or \emph{weakly pseudoconvex}, if it admits a smooth psh
exhaustion. A smooth function on a complex space is locally the restriction
of a smooth function in an ambient complex Euclidean space.
We consider the following question.

Does every complex manifold with a continuous psh exhaustion also admit a smooth one?

We first learned of the continuous-to-smooth problem for psh exhaustions from Prof.~Xiangyu Zhou in his seminar. Zhou described it as the definition problem of weak pseudoconvexity.
During our subsequent research, we learned that Nakano had already posed the same question.
Nakano asked in 1980 \cite[\S I.1, Problem~1]{Wakabayashi1980} whether \emph{Lelong-pseudoconvex} manifolds are weakly $1$-complete, where Lelong-pseudoconvexity is defined by admitting a continuous
psh exhaustion.

A related approximation question was answered negatively by Forn\ae ss and
Stens\o nes in \cite[Theorem~15.1]{FornaessStensones1987}. They construct a
continuous psh function which is not a pointwise limit of $C^1$ psh functions.
Their example is not an exhaustion and therefore does not settle the above question.

Notably in his thesis \cite{Demailly1982}, Demailly allows an arbitrary psh exhaustion in the definition of weak pseudoconvexity. On a K\"ahler manifold, a continuous psh exhaustion already gives a complete K\"ahler metric, as needed for his $L^2$ estimates for solving $\barp$-equations \cite[Theorems~1.3 and~4.1]{DemaillyL2}.

\subsection{Main Results}
We first construct as follows a three dimensional counterexample to Nakano's question.

\begin{theorem}\label{thm:main}
There exists a connected quasi-projective threefold
$M$ admitting a psh exhaustion of class $C^{0,1}_{\mathrm{loc}}$
but no psh exhaustion of class $C^{1,0}_{\mathrm{loc}}$.
\end{theorem}

Here by $C^{k,\alpha}_{\mathrm{loc}}$, for $k\ge0$ an integer and
$0\le\alpha\le1$, we mean $C^k$ functions whose derivatives of order $k$
are locally $\alpha$-H\"older in real coordinates. Thus
$C^{0,1}_{\mathrm{loc}}$ means locally Lipschitz. At H\"older-exponent zero we also write $C^k=C^{k,0}_{\mathrm{loc}}$, because continuous derivatives are bounded on compact subsets.

The construction uses Grauert's ruled-surface example
\cite[\S4, 8(d)]{Grauert1962} and Koike's variant
\cite[Example~4.1]{Koike2021}. In each case the ruled surface $S$ has a
negative section $Y$ and a distinguished line bundle $L$. This bundle
is nef and big (Proposition~\ref{prop:ruled-geometry}) and admits a
locally Lipschitz semipositive metric (Proposition~\ref{prop:continuous-metric}).
By Proposition~\ref{prop:no-metric}, no neighborhood of $Y$ carries
a $C^1$ semipositive metric on $L$. A Hermitian metric $h$ is
semipositive if its weights
$\varphi=-\log\|e\|_h^2$ in local holomorphic frames $e$ are psh. Unless otherwise specified, semipositive line bundles are understood to admit a smooth semipositive Hermitian metric. And we explicitly use the expression ``continuous semipositive Hermitian metric'', when only continuity is assumed. For a regularity class $\mathcal R$, a semipositive Hermitian metric of class $\mathcal R$ means a metric whose local weights $\varphi$ are real-valued plurisubharmonic functions of class $\mathcal R$. For nonsmooth metrics, curvature inequalities are understood in the sense of currents.
We take $M=\Tot(L^{-1})$, the total space of the dual line bundle. By the regularity criterion
(Theorem~\ref{cor:criterion}),
\[
\begin{aligned}
&M\text{ has a psh exhaustion of class }\mathcal R
\\&\qquad\Longleftrightarrow\quad
L\text{ has a semipositive metric of class }\mathcal R.
\end{aligned}
\]
This equivalence holds for every holomorphic line bundle over
a compact complex manifold and every class $\mathcal R$ in
\eqref{eq:regularity-classes}, including $C^\omega$.
The metric obstruction on $L$ therefore rules out every
$C^1$ psh exhaustion of $M$.

In the higher-rank case, applying the line bundle criterion to $\OO_{\PP(E^*)}(1)$, we deduce in Corollary~\ref{cor:vector-bundle-criterion} that
$\Tot(E^*)$ admits a psh exhaustion of the regularity class $\mathcal R$ if and only if $\OO_{\PP(E^*)}(1)$ admits a semipositive Hermitian metric of class $\mathcal R$ ($\mathcal R\neq C^\omega$). Moreover, without a regularity
assumption on the exhaustion, the corresponding conditions are the existence of locally bounded psh metric weights on $L$ and on $\OO_{\PP(E^*)}(1)$ respectively
(Proposition~\ref{prop:bounded-weight-criterion} and Corollary~\ref{cor:vector-bundle-bounded-weights}).

Note that the threefold in Theorem~\ref{thm:main} is quasi-projective and hence K\"ahler. To get a non-K\"ahler example, one can take its
product with a Hopf surface $H$, which gives an example in dimension five.
To stay in dimension three, we can modify $M$ over a single point.

\begin{theorem}\label{thm:nonkahler-threefold}
Let $M$ be as in Theorem~\ref{thm:main}. For every $x\in M$,
there is a proper modification of threefolds $\mu:N\to M$ such that $N$ is
non-K\"ahler and the restriction
\[
 \mu:N\setminus\mu^{-1}(x)\longrightarrow M\setminus\{x\}
\]
is biholomorphic. In particular, $N$ admits a locally Lipschitz psh
exhaustion but no $C^1$ psh exhaustion.
\end{theorem}

Next, we prove that Nakano's question has an affirmative answer in dimension two, even when the given exhaustion is discontinuous.
The following result for normal surfaces will be shown in Section~\ref{sec:surfaces}.

\begin{theorem}\label{thm:surface-introduction}
Let $Y$ be a connected normal complex surface. The following conditions
are equivalent.
\begin{enumerate}[label=\textup{(\roman*)},leftmargin=*]
\item $Y$ admits a psh exhaustion.
\item There is a proper resolution $\pi:X\to Y$ such that $X$ admits
a psh exhaustion.
\item $Y$ admits a smooth psh exhaustion $\psi$ with the following
property. For each $p\in Y_{\rm sing}$ there are a neighborhood $B$
of $p$ and a function $g\in\OO_Y(B)$ such that
$\psi|_B=\operatorname{Re}g$.
\end{enumerate}
In particular, for $\psi$ in \textup{(iii)}, $\psi\circ\pi$ is a smooth
psh exhaustion on $X$ for every proper resolution $\pi:X\to Y$.
\end{theorem}

On a resolution $\pi:X\to Y$ of a normal surface, we choose the smooth
exhaustion to be pluriharmonic near the exceptional fibers. Near each such
fiber it has the form $\operatorname{Re}(g\circ\pi)$ with $g$ holomorphic
on $Y$ near the singular point (Lemma~\ref{lem:surface-fiber-descent}).
Proposition~\ref{prop:weak-normal-surfaces} gives separate weakly normal
examples in which \textup{(ii)}$\Rightarrow$\textup{(i)} and
\textup{(i)}$\Rightarrow$\textup{(iii)} fail. The second surface admits a
smooth psh exhaustion. Condition \textup{(iii)} would force its singular
line $\C$ to admit a harmonic exhaustion. For reduced surfaces with compact singular
locus the three conditions are again equivalent
(Remark~\ref{rem:compact-singular-surfaces}).

Combining the boundary criterion
\cite[Corollary~2.5]{VijituForum2022} with relative Remmert
reduction and the descent and Steinness results in
\cite[Propositions~3.1, 4.2, and~4.4]{Vajaitu2022}, we obtain
the following statement.

\begin{theorem}\label{thm:fiber-introduction}
Let $X$ be a reduced complex space admitting a psh exhaustion
$\rho:X\to[-\infty,\infty)$, and let $F:X\to S$ be a
holomorphic map to a Stein space.
Suppose that every irreducible component of every reduced
fiber of $F$ is either compact or Stein.
Then $X$ is holomorphically convex.
\end{theorem}

The exhaustion may be discontinuous and may take the value
$-\infty$. The theorem allows compact and noncompact fiber
components of arbitrary dimension and imposes no purity
assumption on $X$.
Corollary~\ref{cor:curve-rank-recovery} extends
\cite[Theorem~1.1]{VijituForum2022} to arbitrary psh exhaustions,
using \cite[Theorem~3.1]{VijituForum2022}.
Its hypotheses also cover spaces excluded by the singular-locus
and rank assumptions of that result; see
Remark~\ref{rem:curve-singular-example}.

To \emph{regularize} a psh exhaustion means here to construct a smooth
psh exhaustion on the same space. The given exhaustion in
Theorem~\ref{thm:surface-introduction} may be discontinuous and may
take the value $-\infty$.

\subsection{Applications to earlier problems}\label{subsec:applications}

\begin{enumerate}[label=\textbf{(\roman*)},widest=iii,leftmargin=*]
\item \textbf{Nakano's question.}
Theorem~\ref{thm:surface-introduction} and \ref{thm:main} imply that the answer is affirmative in dimension $n\leq2$ whereas negative in dimension $n\geq3$.

\item \textbf{Tosatti's bounded-potential question.}
Tosatti asked whether $c_1(L)$ contains a closed positive current
with bounded local potentials and minimal singularities in Grauert's
original example or its modification (cf. \cite{FilipTosatti2018} and \cite{Zhang2025}).
In both cases, the curvature of the metric that we construct in
Proposition~\ref{prop:continuous-metric} gives such a current.

\item \textbf{The criteria of Ohsawa and V\^{\i}j\^{\i}itu.}
Let $X$ be a connected noncompact smooth surface with a continuous psh exhaustion. Ohsawa in \cite{Ohsawa1981} had shown that $X$ is holomorphically convex if and only if $\OO(X)\ne\C$. Later V\^{\i}j\^{\i}itu proved this equivalence for singular surfaces with an arbitrary psh exhaustion \cite[Theorem~1.1]{Vajaitu2022}.
His higher-dimensional criterion assumes a continuous psh exhaustion
on a space $X$ of pure dimension $n$, with each connected component
of $X_{\rm sing}$ compact. It also requires
$\operatorname{rank}_x\OO(X)=n-1$ at every smooth point outside a
compact set \cite[Theorem~1.1]{VijituForum2022}.
Our Theorem~\ref{thm:fiber-introduction} generalizes those results.

\item \textbf{Ohsawa's seminegative converse.}
Ohsawa in \cite[\S6]{Ohsawa2021} observed that the total space of a seminegative
holomorphic line bundle over a compact complex manifold
is weakly $1$-complete and asked whether the converse also holds.
For holomorphic line bundles over arbitrary
compact complex manifolds,
Theorem~\ref{thm:regularity-criterion} proves the smooth
converse: $\Tot(L^{-1})$ is weakly $1$-complete if and only
if $L$ admits a smooth semipositive Hermitian metric.
The theorem also preserves every $C^r$, local H\"older,
and real analytic class in \eqref{eq:regularity-classes}. Moreover,
Proposition~\ref{prop:bounded-weight-criterion} shows that
$\Tot(L^{-1})$ admits a psh exhaustion if and only if
$L$ admits a singular Hermitian metric with locally bounded
psh weights.
For a holomorphic vector bundle $E\to X$ over a compact
complex manifold,
Corollary~\ref{cor:vector-bundle-criterion} shows that
$\Tot(E^*)$ admits a psh exhaustion of class $C^r$ or
local H\"older iff $\OO_{\mathbf{P}(E^*)}(1)$ admits
a semipositive Hermitian metric of the same class.
For arbitrary psh exhaustions, the corresponding condition
is the existence of locally bounded psh metric weights
on $\OO_{\mathbf{P}(E^*)}(1)$
(Corollary~\ref{cor:vector-bundle-bounded-weights}).
\end{enumerate}
\subsection*{Acknowledgement}
Our research is based on numerous dialogues with LLMs including ChatGPT-6-Astra. We appreciate Prof. Xiangyu Zhou and members in Zhou's seminar for useful discussions.

\section{Distinguished line bundles on Grauert's ruled surface}\label{sec:metrics}

\subsection{Grauert's example}\label{sec:ruled}

Let $B$ be a smooth connected projective curve of genus $g\ge2$, let
$F$ be a line bundle of degree $d>0$, and choose
$0\ne\xi\in H^1(B,F)$. Let
\begin{equation}\label{eq:extension-intro}
0\longrightarrow F\longrightarrow E\longrightarrow\OO_B
\longrightarrow0
\end{equation}
be a non-split extension with class $\xi$. We write $\PP(E)=\PP_{\mathrm{lines}}(E)$ for the
bundle of lines in $E$, with tautological line bundle $\OO_{\PP(E)}(-1)$.
Set
\begin{equation}\label{eq:main-line}
 S=\PP(E),\qquad \pi:S\to B,\qquad
 Y=\PP(F),\qquad \boxed{L=\OO_S(Y)\otimes\pi^*F}.
\end{equation}

For every $g\ge2$, we can take $F=K_B$, since we have
\[
 \deg K_B=2g-2>0,\qquad
 H^1(B,K_B)\simeq H^0(B,\OO_B)^*\simeq\C.
\]
And for $g=2$, we can take $F=\OO_B(p)$ for some $p\in B$.
A nonconstant meromorphic function with at most a simple pole at $p$
would give a degree-one map $B\to\PP^1$, contradicting the choice of $B$. Thus $h^1(B,\OO_B(p))=h^0(B,\OO_B(p))=1$.
These two choices of $F$ recover Grauert's example \cite[\S4, 8(d)]{Grauert1962} and Koike's variant \cite[Example~4.1]{Koike2021} for $F=\OO_B(p)$ and $F=K_B$ respectively.

Let $q:E\to\OO_B$ denote the quotient map in
\eqref{eq:extension-intro}. On a sufficiently fine open cover
$\{U_j\}$ of $B$, choose holomorphic frames $f_j$ of $F|_{U_j}$
and holomorphic sections $v_j\in H^0(U_j,E)$ satisfying
$q(v_j)=1\in H^0(U_j,\OO_B)$. On overlaps, write
\[
 f_k=g_{jk}f_j,\qquad v_k=v_j+c_{jk}f_j.
\]
The cocycle $\{v_k-v_j=c_{jk}f_j\}$ represents $\xi$.
On $S\setminus Y$, write a line as $[t_jf_j+v_j]$. Near $Y$,
write it as $[f_j+w_jv_j]$, with $w_j=1/t_j$ where both coordinates
are defined. Comparing
coefficients on overlaps gives
\begin{equation}\label{eq:affine-transition}
 t_j=g_{jk}t_k+c_{jk},\qquad
 w_j=\frac{w_k}{g_{jk}+c_{jk}w_k},\qquad
 w_k=\frac{g_{jk}w_j}{1-c_{jk}w_j}.
\end{equation}
The quotient map $E\to\OO_B$ induces a section of
$\OO_S(1)$ whose zero divisor is $Y$. Consequently
\begin{equation}\label{eq:restriction}
 \begin{gathered}
 \OO_S(Y)\simeq\OO_S(1),\qquad
 N_{Y/S}\simeq\operatorname{Hom}(F,E/F)\simeq F^{-1},\\
 Y^2=-d,\qquad L|_Y\simeq F^{-1}\otimes F\simeq\OO_Y.
 \end{gathered}
\end{equation}
Let $s_Y$ be the canonical section of $\OO_S(Y)$. Near $Y$,
let $e_j$ be the local holomorphic frame of $\OO_S(Y)$
defined by $s_Y=w_je_j$, and put
$\ell_j=e_j\otimes\pi^*f_j$. Then
\begin{equation}\label{eq:L-transition}
 e_k=\frac{1-c_{jk}w_j}{g_{jk}}e_j,\qquad
 \ell_k=(1-c_{jk}w_j)\ell_j.
\end{equation}
In particular, the frames $\ell_j|_Y$ agree and give the
trivialization in \eqref{eq:restriction}.

\begin{proposition}\label{prop:ruled-geometry}
The line bundle $L$ in \eqref{eq:main-line} is nef and big.
It satisfies $L^2=d$ and $L\cdot Y=0$, while $L\cdot C>0$
for every irreducible curve $C\subset S$ distinct from $Y$.
The line bundle $A=L^{\otimes 2}\otimes\OO_S(-Y)$ is ample.
For every $m>0$, all sections of $L^{\otimes m}$ vanish along $Y$.
In particular, $L$ is not semiample.
\end{proposition}

\begin{proof}
Let $P$ be a fiber of $\pi$. We have
$\pi^*F\equiv (\deg{F})\cdot P=dP$. Hence $L\equiv Y+dP$, and $A\equiv Y+2dP$.
By $Y^2=-d$ from \eqref{eq:restriction}, together with
$Y\cdot P=1$ and $P^2=0$, we obtain
\[
 \begin{aligned}
 L^2&=d,  & L\cdot Y&=0, & L\cdot P&=1,\\
 A^2&=3d, & A\cdot Y&=d, & A\cdot P&=1.
 \end{aligned}
\]
Now let $C$ be an irreducible curve distinct from $Y$ and any fiber of $\pi$, $\tilde{C}$ being the normalization. Then $P\cdot C=\deg_B \tilde{C}> 0$, and $Y\cdot C\ge 0$. Thus
\[
 L\cdot C=Y\cdot C+dP\cdot C>0,\qquad
 A\cdot C=Y\cdot C+2dP\cdot C>0.
\]
It follows that $L$ is nef and big. As for $A$, both the self-intersection and the degree on every irreducible curve are positive, so $A$ is ample by the Nakai--Moishezon criterion.

We claim that $S\setminus Y$ contains no compact irreducible curve.
Indeed, suppose $D$ were such a curve,  $\nu:\widetilde D\to D$ being its normalization.
Since no fiber of $\pi$ contains $D$, $p=\pi\circ\nu:\widetilde D\to B$ is surjective and finite.
Write $n=\deg p$. For each regular value $b\in U_j$, let
\[
 a_j(b)=\frac{1}{n}\sum_{x\in p^{-1}(b)}t_j\bigl(\nu(x)\bigr).
\]
Then $a_j$ defines a holomorphic function on the set of regular values of $p$.
If $b_0\in U_j$ is a branch value, $t_j\circ\nu$ is locally bounded near $p^{-1}(b_0)$, therefore $a_j$ extends holomorphically on $U_j$.

By averaging \eqref{eq:affine-transition}, we get
$a_j=g_{jk}a_k+c_{jk}$ on $U_j\cap U_k$. Hence
\[
 v_j+a_jf_j
 =v_j+c_{jk}f_j+a_kg_{jk}f_j
 =v_k+a_kf_k.
\]
The local sections $v_j+a_jf_j$ thus define a global section $v$
of $E$ with $q(v)=1$. This splits \eqref{eq:extension-intro},
contradicting $\xi\ne 0$.

Let $m>0$ and $\sigma\in H^0(S,L^{\otimes m})$. Since $L|_Y\simeq \OO_Y $, $\sigma|_Y$ under the isomorphism is a holomorphic function on the compact connected
curve $Y$, hence is constant. Now assume otherwise $\sigma|_Y\neq0$, then $\{\sigma=0\}\subset S\setminus Y$.
For any fiber $P$ of $\pi$, the section $\sigma|_{P\cap Y}\neq0$. Since $L^{\otimes m}|_P\simeq\OO_{\PP^1}(m)$,
$\sigma|_P$ has exactly $m$ zeros, counted with multiplicity.
In particular, $\{\sigma=0\}\neq\emptyset$ with the irreducible components being compact irreducible curves in $S\setminus Y$, contradicting what we have just claimed. Therefore we conclude that $\sigma|_Y=0$ for every $\sigma\in H^0(S,L^{\otimes m})$ and $L$ is not semiample.
\end{proof}

\subsection{$C^1$ obstruction}

The weight of a semipositive metric on $L|_Y\simeq\OO_Y$ is globally well-defined subharmonic and hence are constant in the frames $\ell_j$ on $Y$. To prove the non-existence of $C^1$-semipositive metrics on $L$, we first show the following lemma.

\begin{lemma}\label{lem:first-normal}
Let $D\subset\C$ be a disc and let $\varphi$ be a real-valued
$C^1$ psh function on a neighborhood of $D\times\{0\}$ in
$\C^2$. If $\varphi(z,0)$ is constant, then
$b(z)=\partial_w\varphi(z,0)$ is holomorphic.
\end{lemma}
\begin{proof}
WLOG, we may assume that $\varphi(z,0)=0$.
Since $\varphi$ is $C^1$, we write
\begin{equation}\label{eq:first-normal-expansion}
 \varphi(z,w)=2\operatorname{Re}(b(z)w)+o(|w|),
\end{equation}
where the remainder $o(|w|)$ is uniform for $z$ in compact subsets of $D$.

Let $f$ be holomorphic on $D$. For every relatively compact subdisc $D'\Subset D$ and sufficiently small
$t>0$,
\[
 u_t^\pm(z)=\frac{\varphi(z,\pm tf(z))}{t}
\]
are subharmonic on a neighborhood of $\overline{D'}$.
Since $f$ is bounded on $\overline{D'}$, by \eqref{eq:first-normal-expansion}, as $t\to0^+$,
\[
 u_t^\pm\longrightarrow h^\pm:=\pm2\operatorname{Re}(bf)
 \quad\text{uniformly on }\overline{D'}.
\]

We justify explicitly that these limits are subharmonic.
For every closed disc $\overline{\Delta(a,r)}\Subset D$,
the submean inequality gives, for all sufficiently small $t>0$,
\[
 u_t^\pm(a)\le
 \frac{1}{2\pi}\int_0^{2\pi}
 u_t^\pm(a+re^{\sqrt{-1}\theta})\,d\theta.
\]
By the local uniform convergence, we can pass to the limit:
\[
 h^\pm(a)\le
 \frac{1}{2\pi}\int_0^{2\pi}
 h^\pm(a+re^{\sqrt{-1}\theta})\,d\theta.
\]
Since $b$ is continuous, both $h^\pm$ are continuous and thus subharmonic.
As $h^-=-h^+$, $\operatorname{Re}(bf)$ is therefore harmonic.

Taking $f=1,\sqrt{-1}$ shows that the real and imaginary parts
of $b$ are harmonic; in particular, $b$ is smooth.
Taking $f=z,\sqrt{-1}z$ likewise shows that $zb$ is harmonic.
Hence
\[
 0=\Delta(zb)=z\Delta b+4\partial_{\bar z}b
   =4\partial_{\bar z}b.
\]
Therefore $b$ is holomorphic.
\end{proof}

\begin{proposition}\label{prop:no-metric}
For every $m\ge1$, no neighborhood of $Y$ carries a $C^1$ Hermitian metric on $L^{\otimes m}$ with psh weights.
\end{proposition}
\begin{proof}
It suffices to prove the assertion for $m=1$. Recall that the weights $\varphi_j=-\log\|\ell_j\|_h^2$ of a
Hermitian metric $h$ on a line bundle satisfy
\begin{equation}\label{eq:metric-transition}
 \varphi_k=\varphi_j-\log|\gamma_{jk}|^2
 \qquad\text{when }\ell_k=\gamma_{jk}\ell_j.
\end{equation}
With $d^c=\tfrac{\sqrt{-1}}{4\pi}(\barp-\partial)$ and
$\ddc=\tfrac{\sqrt{-1}}{2\pi}\partial\barp$, the curvature is
$\Theta_h=\ddc\varphi_j$, understood in the sense of
currents when the weights are not $C^2$.

Assume otherwise that on some neighborhood of $Y$, we can find a Hermitian metric on $L$ whose local weights $\varphi_j$ in the frames $\ell_j$ are $C^1$ and psh. By \eqref{eq:L-transition}, the transition factors are $\gamma_{jk}=1-c_{jk}w_j$. Putting this into \eqref{eq:metric-transition}, we have
\begin{equation}\label{eq:first-order-weight}
 \varphi_k(z,w_k) = \varphi_j(z,w_j)-\log|1-c_{jk}w_j|^2.
\end{equation}
Since $L|_Y\simeq\OO_Y$, the functions $\varphi_j|_Y$ agree on overlaps and give a global subharmonic function on the compact connected curve $Y$. Thus $\varphi_j|_Y$ must be constant. Applying Lemma~\ref{lem:first-normal}, we see that $b_j(z)=\partial_{w_j}\varphi_j(z,0)$ is holomorphic on $U_j$. Also, \eqref{eq:affine-transition} shows that $\partial w_k/\partial w_j=g_{jk}$ along $Y$. If we differentiate \eqref{eq:first-order-weight} with respect to $w_j$ at $w_j=0$, we get $g_{jk}b_k=b_j+c_{jk}$. Then on $U_j\cap U_k$, we have
\[
 v_k-b_kf_k = v_j+(c_{jk}-g_{jk}b_k)f_j = v_j-b_jf_j.
\]
So the local sections $v_j-b_jf_j$ patch together to a global holomorphic section $s$ of $E$ with $q(s)=1$. This splits \eqref{eq:extension-intro}, contradicting $\xi\neq 0$.
\end{proof}

Note that Koike's obstruction theorem \cite[Theorem~1.4]{Koike2021} applies to $C^\infty$ weights, and Wu also computed the $C^\infty$ obstruction for Grauert's example \cite[Example~3.7]{Wu2026}. Here Lemma~\ref{lem:first-normal} lets us rule out $C^1$ weights directly.

\subsection{From local to global Lipschitz metrics}\label{sec:cusp}

\begin{lemma}[Local Lipschitz metric]\label{lem:cusp}
Let $D\subset X$ be a compact smooth connected curve with $D^2<0$ in a complex surface $X$, and let $H$ be a holomorphic line bundle near $D$ whose restriction $H|_D$ admits a smooth flat Hermitian metric. Let $s_D$ denote the canonical section of $\OO_X(D)$ vanishing along $D$. Then we can find a neighborhood $U$ of $D$, smooth Hermitian metrics $h_0$ on $H|_U$ and $h_D$ on $\OO_X(D)|_U$, and a constant $\Lambda>0$ so that the metric
\[
 h_{\mathrm{loc}}=h_0e^{-\Lambda s},
 \qquad s=\|s_D\|_{h_D},
\]
has locally Lipschitz psh weights on $U$, and its weights are smooth and strictly psh on $U\setminus D$.
\end{lemma}

\begin{proof}
We first extend the flat metric on $H|_D$ to a smooth metric $h_0$ near $D$ and denote its curvature by $\theta=\Theta_{h_0}(H)$, so that $\theta|_{TD}=0$. As $\deg N_{D/X}=D^2<0$, we can construct a smooth metric on $N_{D/X}$ with strictly negative curvature. Indeed, choose a smooth positive $(1,1)$-form $\omega$ on $D$ with $\int_D\omega=1$, and let $h_N$ be any smooth metric on $N_{D/X}$ with curvature $\alpha$. Since $\int_D\alpha=D^2$, the form $D^2\omega-\alpha$ has integral zero on $D$. Thus we can solve $\ddc u=D^2\omega-\alpha$ for a smooth real function $u$ on $D$. Then $\widetilde h_N=h_Ne^{-u}$ has curvature $\alpha+\ddc u=D^2\omega<0$. Since $N_{D/X}\simeq\OO_X(D)|_D$, we extend $\widetilde h_N$ to a smooth Hermitian metric $h_D$ on $\OO_X(D)$ near $D$. Write $\eta=-\Theta_{h_D}(\OO_X(D))$, $q=\|s_D\|_{h_D}^2$, and $s=q^{1/2}$. Then we have $\eta|_{TD}>0$.

Around any point of $D$, we take local coordinates $(z,w)$ with $D=\{w=0\}$ and a local holomorphic frame $e$ of $\OO_X(D)$ such that $s_D=we$. Write $\|e\|_{h_D}^2=e^\beta$. Then we get
\begin{equation}\label{eq:baseline-metric}
 q=|w|^2e^\beta,\qquad s=|w|e^{\beta/2},\qquad \eta=\ddc\beta.
\end{equation}
We cover $D$ by finitely many relatively compact charts. After shrinking them if needed, we may assume that $|w\beta_w|\le 1/2$ holds on each chart. Consider the smooth $(1,0)$-frame
\[
 V_1=\partial_z-\frac{w\beta_z}{1+w\beta_w}\partial_w,\qquad V_2=\partial_w.
\]
Along $D$ we just get $V_1|_D=\partial_z$, while off $D$ a quick check gives $\partial\log q(V_1)=0$ and $\partial\log q(V_2)=w^{-1}+\beta_w$. Since $s=\exp(\tfrac12\log q)$, direct differentiation on $U\setminus D$ gives
\begin{equation}\label{eq:scaled-cusp}
 \ddc s=\frac{s}{2}\eta+\frac{s}{4}\frac{\sqrt{-1}}{2\pi}\partial\log q\wedge\barp\log q.
\end{equation}
Now we evaluate these forms in the frame $(V_1,V_2)$, dropping the common factor $\sqrt{-1}/(2\pi)$ for simplicity. We get
\[
 (\ddc s)_{1\bar1}=\frac{s}{2}\eta_{1\bar1},\qquad
 (\ddc s)_{1\bar2}=\frac{s}{2}\eta_{1\bar2},\qquad
 (\ddc s)_{2\bar2}=\frac{s}{2}\eta_{2\bar2}+\frac{s}{4}|w^{-1}+\beta_w|^2.
\]
Note that $(V_1,V_2)$ is just a smooth frame, which is fine because we only compute tensor components pointwise.

Since $\beta$ is bounded on our finite cover of charts, we can find uniform constants $c_0,C_0>0$ with $c_0|w|\le s\le C_0|w|$. Using $|1+w\beta_w|\ge 1/2$, we see that on $U\setminus D$,
\[
 \frac{s}{4}|w^{-1}+\beta_w|^2
 =\frac{s}{4|w|^2}|1+w\beta_w|^2
 \ge\frac{s}{16|w|^2}
 \ge\frac{c_0^2}{16s}.
\]
We also have $\eta_{1\bar1}>0$ near $D$. As for $\theta$, it is smooth and $\theta_{1\bar1}|_D=0$, so $\theta_{1\bar1}=O(s)$. After shrinking $U$ around $D$, we can choose constants $a,b,C>0$, independent of the chart, such that
\begin{equation}\label{eq:cusp-estimates}
 \begin{aligned}
 (\ddc s)_{1\bar1}&\ge as,&
 (\ddc s)_{2\bar2}&\ge b/s,&
 |(\ddc s)_{1\bar2}|&\le Cs,\\
 \theta_{1\bar1}&\ge-Cs,&
 \theta_{2\bar2}&\ge-C,&
 |\theta_{1\bar2}|&\le C.
 \end{aligned}
\end{equation}
Now we take $\Lambda>0$ large enough so that
\begin{equation}\label{eq:cusp-coefficient}
 \Lambda a-C>0,\qquad
 (\Lambda a-C)\frac{\Lambda b}{2}>(C+1)^2.
\end{equation}
Then we shrink $U$ further until $Cs\le \Lambda b/2$ and $\Lambda Cs\le 1$. Let $T=\theta+\Lambda\ddc s$. From \eqref{eq:cusp-estimates}, we have $T_{1\bar1}\ge(\Lambda a-C)s>0$, $T_{2\bar2}\ge\Lambda b/(2s)>0$, and $|T_{1\bar2}|\le C+1$. Hence
\[
 \det T\ge(\Lambda a-C)\frac{\Lambda b}{2}-(C+1)^2>0,
\]
so $T$ is strictly positive on $U\setminus D$.

If $\varphi_0$ is a local weight of $h_0$, then $\varphi_0+\Lambda s$ is a local weight of $h_{\mathrm{loc}}$. It is smooth and strictly psh on $U\setminus D$, and continuous across $D$. By the removable singularity theorem for psh functions, it is psh on $U$. Since $s=|w|e^{\beta/2}$ is locally Lipschitz, we conclude that $h_{\mathrm{loc}}$ has locally Lipschitz psh weights on $U$.
\end{proof}

\begin{proposition}[Global Lipschitz metric]\label{prop:global-cusp}
Let $X$ be a smooth projective surface, $D\subset X$ a smooth connected curve with $D^2<0$, and $H$ a holomorphic line bundle such that $H|_D$ admits a smooth flat metric. Assume that for some positive integers $m$ and $a_0$, the line bundle $A=H^{\otimes m}\otimes\OO_X(-a_0D)$ is ample. Then $H$ admits a locally Lipschitz semipositive Hermitian metric which is smooth with strictly positive curvature on $X\setminus D$.
\end{proposition}
\begin{proof}
Let $U,h_0,h_D,\Lambda$ be as in Lemma~\ref{lem:cusp}. After shrinking $U$ slightly, we extend $h_0$ and $h_D$ smoothly to all of $X$ without changing them on $U$. We still write $q=\|s_D\|_{h_D}^2$, $s=q^{1/2}$, $\theta=\Theta_{h_0}(H)$, and $u_{\mathrm{loc}}=\Lambda s$. On $U$, the metric $h_0e^{-u_{\mathrm{loc}}}$ has locally Lipschitz psh weights which are smooth and strictly psh on $U\setminus D$.

Since $A$ is ample, there exists a smooth Hermitian metric $h_A$ on $A$ with strictly positive curvature $\omega_A=\Theta_{h_A}(A)$. By the isomorphism $H^{\otimes m}\simeq A\otimes\OO_X(a_0D)$, we may write
\[
 h_A\otimes h_D^{a_0}=h_0^m e^{-G}
\]
for some smooth real function $G$ on $X$. Taking curvatures, we have
\[
 m\theta+\ddc G=\omega_A+a_0\Theta_{h_D}(\OO_X(D)).
\]
By the Poincar\'e--Lelong formula,
\begin{equation}\label{eq:PL}
 \ddc\log q=[D]-\Theta_{h_D}(\OO_X(D)),
\end{equation}
where $[D]$ is the integration current along $D$. Define $\psi=(G+a_0\log q)/m$. Then
\begin{equation}\label{eq:log-curvature}
 \theta+\ddc\psi=\frac{1}{m}\omega_A+\frac{a_0}{m}[D].
\end{equation}
In particular, on $X\setminus D$ the metric $h_0e^{-\psi}$ is smooth with strictly positive curvature. Moreover, $\psi$ tends uniformly to $-\infty$ near $D$.

We glue $u_{\mathrm{loc}}$ and $\psi$ via a regularized maximum. Fix $\varepsilon>0$ and let $\chi_\varepsilon\ge 0$ be an even smooth function supported in $(-\varepsilon,\varepsilon)$ with $\int_\R\chi_\varepsilon(a)\,da=1$. Define
\[
 \rho_\varepsilon(t)=\int_\R |t-a|\chi_\varepsilon(a)\,da,\qquad
 \mathcal M_\varepsilon(x,y)=\frac{x+y+\rho_\varepsilon(x-y)}{2}.
\]
Since $\rho_\varepsilon''\ge 0$ and $|\rho_\varepsilon'|\le 1$, $\mathcal M_\varepsilon$ is smooth, convex, and nondecreasing in each variable. Note that $\mathcal M_\varepsilon(x+c,y+c)=c+\mathcal M_\varepsilon(x,y)$, and $\mathcal M_\varepsilon(x,y)=\max\{x,y\}$ whenever $|x-y|\ge\varepsilon$. Let $\Levi_f(v)=\sum_{j,k}f_{z_j\bar z_k}v_j\overline{v_k}$ be the Levi form of a smooth function $f$. By convexity and the chain rule,
\[
 \Levi_{\mathcal M_\varepsilon(p_1,p_2)}(v)\ge\sum_{j=1}^2 (\mathcal M_\varepsilon)_j(p_1,p_2)\,\Levi_{p_j}(v).
\]
Here the two coefficients on the right are nonnegative and add up to $1$, so $\mathcal M_\varepsilon(p_1,p_2)$ is smooth and strictly psh whenever both $p_1$ and $p_2$ are.

Since $X$ is compact and $q$ vanishes precisely on $D$, we can choose $b>0$ small enough that $\{q\le 2b\}\subset U$. First choose $N\in\R$ large enough that the first inequality in \eqref{eq:metric-collars} holds on the compact set $\{b/2\le q\le b\}$. With $N$ fixed, since $u_{\mathrm{loc}}\ge 0$ and $\psi\to-\infty$ uniformly near $D$, we can take $0<a<b/4$ small enough so that
\begin{equation}\label{eq:metric-collars}
 \begin{aligned}
 \psi+N&>u_{\mathrm{loc}}+2\varepsilon
   &&\text{on }\{b/2\le q\le b\},\\
 \psi+N&<u_{\mathrm{loc}}-2\varepsilon
   &&\text{on }\{0<q\le 2a\}.
 \end{aligned}
\end{equation}
We define $h=h_0e^{-u}$ by
\begin{equation}\label{eq:global-metric}
 u=
 \begin{cases}
 u_{\mathrm{loc}},&q\le a,\\
 \mathcal M_\varepsilon(u_{\mathrm{loc}},\psi+N),&a<q<b,\\
 \psi+N,&q\ge b.
 \end{cases}
\end{equation}
By \eqref{eq:metric-collars}, these three definitions agree on neighborhoods of $\{q=a\}$ and $\{q=b\}$. Let $\varphi_0$ be a local weight of $h_0$. On $\{a<q<b\}$, we have
\[
 \varphi_0+u=\mathcal M_\varepsilon(\varphi_0+u_{\mathrm{loc}},\varphi_0+\psi+N).
\]
Both arguments are smooth and strictly psh there, hence $\varphi_0+u$ is also smooth and strictly psh. On $\{q\le a\}$ we obtain the metric of Lemma~\ref{lem:cusp}. On $\{q\ge b\}$ the curvature is $\omega_A/m>0$. Therefore $h$ is a locally Lipschitz semipositive Hermitian metric on $X$ which is smooth with strictly positive curvature on $X\setminus D$.
\end{proof}

\begin{proposition}\label{prop:continuous-metric}\label{sec:global}
For the ruled surface \eqref{eq:main-line}, $L$ admits a locally Lipschitz semipositive Hermitian metric that is smooth with strictly positive curvature on $S\setminus Y$. In particular, its curvature current has bounded local potentials and minimal singularities.
\end{proposition}
\begin{proof}
By \eqref{eq:restriction} and Proposition~\ref{prop:ruled-geometry}, we have $Y^2=-d<0$, $L|_Y\simeq\OO_Y$, and $L^{\otimes 2}\otimes\OO_S(-Y)$ is ample. Applying Proposition~\ref{prop:global-cusp} to $(S,Y,L,2,1)$, we obtain the desired metric. Since the local weights are bounded, the curvature current has minimal singularities.
\end{proof}

\begin{remark}\label{rem:minimal}
For genus $g=2$, taking $F=\OO_B(p)$ gives $(Y^2,L^2)=(-1,1)$, and taking $F=K_B$ gives $(Y^2,L^2)=(-2,2)$. For both classes studied in \cite[Section~4]{Zhang2025}, Proposition~\ref{prop:continuous-metric} gives a closed positive current with bounded local potentials and minimal singularities. On the other hand, Proposition~\ref{prop:no-metric} rules out $C^1$ semipositive weights in both cases.
\end{remark}

\section{The regularity criterion}\label{sec:radius}
\subsection{Psh exhaustions and weights for line bundles}\label{subsec:line-bundle-weights}
If $L$ has a continuous semipositive Hermitian metric, then the squared norm on $L^{-1}$ gives a psh exhaustion of $\Tot(L^{-1})$. Conversely, given a psh exhaustion of $\Tot(L^{-1})$, we average it over the fiberwise circle action. Then a large sublevel cuts each fiber in a disc, and the radius of this disc gives a Hermitian metric on $L$. We check that both constructions preserve every regularity class in
\begin{equation}\label{eq:regularity-classes}
\begin{split}
 \mathcal R\in{}&\{C^r:r\in\mathbb Z_{\ge0}\cup\{\infty\}\}
 \cup\{C^\omega\}\\
 &{}\cup\{C^{k,\alpha}_{\mathrm{loc}}:
          k\in\mathbb Z_{\ge0},\ 0<\alpha\le1\}.
\end{split}
\end{equation}
Note that for every $\mathcal R$ in \eqref{eq:regularity-classes}, a positive function $h_j$, its reciprocal $1/h_j$, and $-\log h_j$ belong to the same class.

\begin{lemma}\label{lem:norm}
Let $L\to X$ be a holomorphic line bundle over a compact complex manifold. If $h$ is a semipositive Hermitian metric on $L$ of class $\mathcal R$, then $\rho(v)=\|v\|_{h^{-1}}^2$ is a psh exhaustion of $\Tot(L^{-1})$ of class $\mathcal R$.
\end{lemma}
\begin{proof}
Let $e_j$ be a local holomorphic frame of $L$ over $B_j\subset X$ with $\|e_j\|_h^2=e^{-\varphi_j}$. For $v=\lambda_j e_j^*$, we have
\begin{equation}\label{eq:local-norm}
 \rho(z,\lambda_j)=|\lambda_j|^2e^{\varphi_j(z)},
\end{equation}
which clearly lies in $\mathcal R$. Fix a smooth Hermitian metric $k$ on $L^{-1}$. As $X$ is compact, the positive continuous function $\|v\|_{h^{-1}}^2/\|v\|_k^2$ has a minimum $m>0$ on $X$, so
\[
 \rho(v)\ge m\|v\|_k^2.
\]
Hence every sublevel $\{\rho\le c\}$ is a closed subset of a compact disc bundle, and is compact. Outside the zero section, $\log\rho=\log|\lambda_j|^2+\varphi_j$ is psh, so $\rho=e^{\log\rho}$ is psh there. By continuity across the zero section and removability, $\rho$ is psh on $\Tot(L^{-1})$.
\end{proof}

\begin{lemma}\label{lem:average}
Let a compact group $G$ act continuously on a locally compact Hausdorff space, with normalized Haar measure $dg$. If $F_0$ is a continuous exhaustion, then $F(x)=\int_G F_0(gx)\,dg$ is also a continuous exhaustion. When $G=S^1$ acts by fiberwise rotations on a holomorphic line bundle, averaging preserves plurisubharmonicity and every regularity class in \eqref{eq:regularity-classes}.
\end{lemma}
\begin{proof}
Let $K$ be a compact neighborhood of a point. On $G\times K$, $(g,x)\mapsto F_0(gx)$ is uniformly continuous, hence $F$ is continuous. Set $K_c=\{F_0\le c\}$. For $x\notin G\cdot K_c$, we have $F_0(gx)>c$ for all $g\in G$, so $F(x)>c$. Thus $\{F\le c\}\subset G\cdot K_c$. As $G\cdot K_c$ is compact, so is $\{F\le c\}$.

For the circle action $R_\theta(v)=e^{\sqrt{-1}\theta}v$, let
\begin{equation}\label{eq:circle-average}
 F(v)=\frac{1}{2\pi}\int_0^{2\pi}F_0(R_\theta v)\,d\theta.
\end{equation}
Translation invariance of $d\theta$ makes $F$ $S^1$-invariant. When $F_0$ is psh, integrating the submean inequality along rotated holomorphic discs shows $F$ is psh.

In real local bundle coordinates $x=(z,\lambda)$, write $T_\theta x=(z,e^{\sqrt{-1}\theta}\lambda)$. For $F_0\in C^r$ ($r\ge 1$), differentiating under the integral sign gives
\[
 D^\beta F(x)=\frac{1}{2\pi}\int_0^{2\pi} D_x^\beta(F_0\circ T_\theta)(x)\,d\theta
 \qquad (|\beta|\le r).
\]
For $F_0\in C^{k,\alpha}_{\mathrm{loc}}$, a finite chart cover of the compact orbit gives a uniform constant $C>0$ with
\[
 |D^\beta(F_0\circ T_\theta)(x)-D^\beta(F_0\circ T_\theta)(y)|\le C|x-y|^\alpha
 \qquad (|\beta|=k),
\]
and integration in $\theta$ passes this bound to $D^\beta F$. As for $F_0\in C^\omega$, $\mathcal G(x,\theta)=F_0(T_\theta x)$ is real analytic near $\{x_0\}\times S^1$. Covering $\{x_0\}\times S^1$ by finitely many analytic charts and using Cauchy's estimates, we get $M,R>0$ such that
\begin{equation}\label{eq:analytic-average-estimate}
 \left|\frac{D_x^\beta\mathcal G(x_0,\theta)}{\beta!}\right|\le MR^{-|\beta|}
 \qquad (\beta\in\mathbb Z_{\ge 0}^{m},\ \theta\in S^1),
\end{equation}
$m$ being the real dimension. The Taylor series in $x$ converges uniformly in $\theta$ on a smaller polydisc around $x_0$, and termwise integration gives $F\in C^\omega$.
\end{proof}

\begin{proposition}\label{prop:radius}
Let $L\to X$ be a holomorphic line bundle over a compact complex manifold. If $\Tot(L^{-1})$ admits a psh exhaustion of class $\mathcal R$ in \eqref{eq:regularity-classes}, then $L$ carries a semipositive Hermitian metric of class $\mathcal R$.
\end{proposition}
\begin{proof}
We replace the given exhaustion by its circle average $F$ in \eqref{eq:circle-average}. Over a trivializing open set $B_j\subset X$ with frame $e_j$ of $L$, define
\[
 U_j(z,t)=F(e^{t/2}e_j^*(z)),\qquad V_j(z,\zeta)=F(e^{\zeta/2}e_j^*(z)).
\]
Both parametrizations are real analytic, so $U_j$ and $V_j$ belong to $\mathcal R$. Since the second parametrization is holomorphic, $V_j$ is psh. By $S^1$-invariance, $V_j(z,\zeta)=U_j(z,\operatorname{Re}\zeta)$. For $\lambda_j\neq 0$, we have $F(\lambda_j e_j^*(z))=U_j(z,\log|\lambda_j|^2)$.

Fix $z\in B_j$ and let $u(t)=U_j(z,t)$. Since $V_j(z,\zeta)$ is subharmonic in $\zeta$ and does not depend on $\operatorname{Im}\zeta$, we have $u''\ge 0$ in the sense of distributions. Hence $u$ is convex. From continuity at the zero section $0_z$ and exhaustiveness of $F$, we have
\begin{equation}\label{eq:radial-limits}
 \lim_{t\to-\infty}u(t)=F(0_z),\qquad
 \lim_{t\to+\infty}u(t)=+\infty.
\end{equation}
A convex function on $\R$ with a finite limit at $-\infty$ is nondecreasing, and it is strictly increasing wherever $u(t)>F(0_z)$. Now we choose $c>\max_{z\in X}F(0_z)$. For every $z\in B_j$, there is a unique $\sigma_j(z)\in\R$ such that
\begin{equation}\label{eq:implicit-radius}
 U_j(z,\sigma_j(z))=c,
 \qquad U_j(z,t)\le c\ \Longleftrightarrow\ t\le\sigma_j(z).
\end{equation}
In particular, we have
\begin{equation}\label{eq:radius-sublevel}
 \{F<c\}\cap L^{-1}|_{B_j}
 =\{(z,\lambda_j):|\lambda_j|^2<e^{\sigma_j(z)}\}.
\end{equation}
For $s_0=\sigma_j(z_0)$ and any $\varepsilon>0$, the strict inequalities $U_j(z_0,s_0-\varepsilon)<c<U_j(z_0,s_0+\varepsilon)$ persist in a neighborhood of $z_0$, forcing $s_0-\varepsilon<\sigma_j(z)<s_0+\varepsilon$; hence $\sigma_j$ is continuous.

Let us check that $-\sigma_j$ is psh. Take a holomorphic map $f$ from a neighborhood of $\overline\Delta$ into $B_j$, where $\Delta=\{\zeta\in\C:|\zeta|<1\}$. Let $H$ be the continuous function on $\overline\Delta$ that is harmonic on $\Delta$ and agrees with $\sigma_j\circ f$ on $\partial\Delta$, and choose $g\in\OO(\Delta)$ with $\operatorname{Re}g=H$. Then $q(\zeta)=F(e^{g(\zeta)/2}e_j^*(f(\zeta)))=U_j(f(\zeta),H(\zeta))$ is subharmonic on $\Delta$, and the right-hand side is continuous up to $\partial\Delta$ with constant boundary value $c$. By the maximum principle and \eqref{eq:implicit-radius}, $q\le c$ implies $H\le\sigma_j\circ f$, and evaluating at $0$ gives
\[
 -\sigma_j(f(0))\le-H(0)=\frac1{2\pi}\int_0^{2\pi}
       -\sigma_j(f(e^{\sqrt{-1}\theta}))\,d\theta,
\]
so $-\sigma_j$ is psh. On overlaps $e_k=g_{jk}e_j$, we have $\lambda_k=g_{jk}\lambda_j$ and hence $\sigma_k=\sigma_j+\log|g_{jk}|^2$ by \eqref{eq:radius-sublevel}. Setting
\begin{equation}\label{eq:radius-metric}
 \psi_j=-\sigma_j,\qquad
 \psi_k=\psi_j-\log|g_{jk}|^2,\qquad
 \|e_j\|_h^2=e^{-\psi_j}=e^{\sigma_j}
\end{equation}
thus yields a continuous Hermitian metric $h$ on $L$ with $\Theta_h(L)=\ddc\psi_j\ge0$.

Now we check that $\sigma_j$ belongs to the same regularity class $\mathcal R$ as $F$. First suppose $F\in C^1$. For any $a<\sigma_j(z)$, convexity of $U_j$ in $t$ gives
\begin{equation}\label{eq:radius-transversality}
 U_{j,t}(z,\sigma_j(z))
 \ge\frac{c-U_j(z,a)}{\sigma_j(z)-a}>0.
\end{equation}
By the implicit function theorem, we get $\sigma_j\in C^r$ whenever $F\in C^r$ ($1\le r\le\infty$). Similarly, the real analytic implicit function theorem gives $\sigma_j\in C^\omega$ when $F\in C^\omega$.

Next assume $F\in C^{0,\alpha}_{\mathrm{loc}}$, and drop the subscript $j$ for convenience. By \eqref{eq:radial-limits}, we can pick $a<b<\sigma(z_0)<d$ with $U(z_0,a)<U(z_0,b)$. By continuity, we can find a relatively compact ball $B$ around $z_0$ and a constant $m>0$ such that $b<\sigma(z)<d$ and $(U(z,b)-U(z,a))/(b-a)\ge m$ for all $z\in\overline B$. Since $U$ is locally $\alpha$-H\"older near $\overline B\times[b,d]$, we have $|U(z,t)-U(w,t)|\le C|z-w|^\alpha$ for all $z,w\in B$ and $t\in[b,d]$. Convexity makes secant slopes nondecreasing, so $U(z,t)-U(z,s)\ge m(t-s)$ whenever $b\le s\le t\le d$. In the case $\sigma(z)\ge\sigma(w)$, this gives
\[
 m|\sigma(z)-\sigma(w)|
 \le U(z,\sigma(z))-U(z,\sigma(w))
 =U(w,\sigma(w))-U(z,\sigma(w))
 \le C|z-w|^\alpha,
\]
and the opposite case follows by swapping $z$ and $w$, giving
\begin{equation}\label{eq:holder-radius}
 |\sigma(z)-\sigma(w)|\le\frac{C}{m}|z-w|^\alpha,
 \qquad 0<\alpha\le 1.
\end{equation}

Finally, suppose $U\in C^{k,\alpha}_{\mathrm{loc}}$ with $k\ge 1$. By the implicit function theorem, we already have $\sigma\in C^k$. On a small convex coordinate chart, the map $x\mapsto(x,\sigma(x))$ is Lipschitz and $U_t(x,\sigma(x))$ has a positive lower bound. Differentiating $U(x,\sigma(x))=c$, we obtain
\[
 \sigma_{x_j}=-\frac{U_{x_j}(x,\sigma(x))}{U_t(x,\sigma(x))},
 \qquad
 U_t(x,\sigma(x))D^\beta\sigma=-P_\beta
 \quad (|\beta|=k).
\]
Here $P_\beta$ is a polynomial in the derivatives of $U$ of order at most $k$ evaluated at $(x,\sigma(x))$ and the derivatives of $\sigma$ of order at most $k-1$. When $k=1$, both numerator and denominator of $\sigma_{x_j}$ are locally $\alpha$-H\"older. When $k\ge 2$, the lower-order derivatives $D^j\sigma$ and $D^jU$ for $j<k$ are locally Lipschitz, while $D^kU\in C^{0,\alpha}_{\mathrm{loc}}$. Since local $\alpha$-H\"older regularity is preserved by precomposing with a Lipschitz map, multiplying, and dividing by the positive function $U_t$, we get $D^\beta\sigma\in C^{0,\alpha}_{\mathrm{loc}}$. By \eqref{eq:radius-metric}, the metric $h$ lies in $\mathcal R$.
\end{proof}

\begin{samepage}
\begin{theorem}[Regularity criterion]\label{cor:criterion}\label{thm:regularity-criterion}
Let $L\to X$ be a holomorphic line bundle over a compact complex manifold, and let $\mathcal R$ be any regularity class in \eqref{eq:regularity-classes}. Then the following two conditions are equivalent:
\begin{enumerate}[label=\textup{(\roman*)},leftmargin=2.5em]
\item $\Tot(L^{-1})$ has a psh exhaustion of class $\mathcal R$.
\item $L$ admits a semipositive Hermitian metric of class $\mathcal R$.
\end{enumerate}
\end{theorem}
\begin{proof}
This follows directly from Proposition~\ref{prop:radius} and Lemma~\ref{lem:norm}.
\end{proof}
\end{samepage}

Note that when $\mathcal R=C^2$, we can also check the equivalence directly via Levi forms. Differentiating $U(z,\sigma(z))=c$ twice and using $V(z,\zeta)=U(z,\operatorname{Re}\zeta)$, we get along $t=\sigma(z)$ that
\begin{equation}\label{eq:radius-Levi}
 \Levi_{-\sigma}(\xi)
 =\frac{\Levi_V(\xi,2\partial\sigma(\xi))}{U_t}\ge 0.
\end{equation}
For the dual norm, direct differentiation and completing the square give
\[
 \Levi_{|\lambda|^2e^\varphi}(\xi,\eta)
 =e^\varphi\bigl(
    |\eta+\lambda\partial\varphi(\xi)|^2
    +|\lambda|^2\Levi_\varphi(\xi)\bigr)\ge 0.
\]

\begin{proof}[Proof of Theorem~\ref{thm:main}]\label{sec:conclusion}
Let $S$, $Y$, and $L$ be as in Section~\ref{sec:metrics}, for instance with $F=K_B$. The map $v\mapsto[(1,v)]$ embeds $M=\Tot(L^{-1})$ into a projective bundle:
\begin{equation}\label{eq:compactification}
 M=\PP(\OO_S\oplus L^{-1})\setminus\PP(L^{-1}).
\end{equation}
Hence $M$ is a connected smooth quasi-projective threefold, and in particular K\"ahler. Let $h$ be the locally Lipschitz semipositive metric on $L$ from Proposition~\ref{prop:continuous-metric}. By Lemma~\ref{lem:norm},
\begin{equation}\label{eq:explicit-exhaustion}
 \rho(v)=\|v\|_{h^{-1}}^2
\end{equation}
is a locally Lipschitz psh exhaustion of $M$. If $M$ admitted a $C^1$ psh exhaustion, then Theorem~\ref{cor:criterion} would give a $C^1$ semipositive Hermitian metric on $L$, contradicting Proposition~\ref{prop:no-metric}.
\end{proof}

\subsection{General psh exhaustions and bounded weights}
\label{subsec:bounded-weights}

We now drop all continuity assumptions and allow exhaustions to take the value $-\infty$. The matching metric condition is that the local weights be locally bounded (that is, bounded both above and below on compact subsets of each trivializing open set).

\begin{proposition}[Bounded-weight criterion]
\label{prop:bounded-weight-criterion}
Let $L\to X$ be a holomorphic line bundle over a compact complex manifold. The following are equivalent:
\begin{enumerate}[label=\textup{(\roman*)},leftmargin=2.5em]
\item $\Tot(L^{-1})$ admits a psh exhaustion.
\item $L$ admits a singular Hermitian metric whose local weights are plurisubharmonic and locally bounded.
\end{enumerate}
\end{proposition}

\begin{proof}
\emph{\textup{(ii)}$\Rightarrow$\textup{(i)}.} Let $\psi_j$ be the locally bounded psh weights in frames $e_j$ over $B_j\subset X$. For $v=\lambda_j e_j^*(z)$, put
\[
 R(v)=|\lambda_j|^2e^{\psi_j(z)}.
\]
By the weight transformation law, $R$ is globally defined on $\Tot(L^{-1})$. Off the zero section, $\log R=\log|\lambda_j|^2+\psi_j(z)$ is psh, hence $R$ is psh there. As $\psi_j$ is locally bounded above, $R\to 0$ uniformly as $\lambda_j\to 0$ over compact subsets of $B_j$. Extending $R=0$ along the zero section gives a psh function on $\Tot(L^{-1})$ by removability. Fix a smooth Hermitian metric $k$ on $L^{-1}$. By compactness of $X$ and local boundedness of $\psi_j$, there are constants $A,B>0$ such that
\[
 A\|v\|_k^2\le R(v)\le B\|v\|_k^2 \qquad (v\in\Tot(L^{-1})).
\]
Thus $\{R<a\}\subset\{\|v\|_k^2\le a/A\}$ for $a>0$ and $\{R<a\}=\varnothing$ for $a\le 0$. Hence $R$ is a psh exhaustion.

\smallskip\noindent\emph{\textup{(i)}$\Rightarrow$\textup{(ii)}.} Let $\rho$ be a psh exhaustion of $\Tot(L^{-1})$, and set $\rho_0=\max\{\rho,0\}$. Then $\rho_0\ge 0$ is finite and locally bounded. Consider its circle average
\[
 F(v)=\frac{1}{2\pi}\int_0^{2\pi}\rho_0(e^{\sqrt{-1}\theta}v)\,d\theta.
\]
Clearly $F\ge 0$ is finite, locally bounded, and $S^1$-invariant. Since $\rho_0$ is bounded above near each compact $S^1$-orbit, for any $v_\nu\to v$ the reverse Fatou lemma gives
\[
 \limsup_{\nu\to\infty}F(v_\nu)
 \le\frac{1}{2\pi}\int_0^{2\pi}\limsup_{\nu\to\infty}\rho_0(e^{\sqrt{-1}\theta}v_\nu)\,d\theta
 \le F(v),
\]
so $F$ is upper semicontinuous. Integrating the submean inequality along rotated holomorphic discs shows $F$ is psh. Whenever $F(v)<a$, we have $\rho_0(e^{\sqrt{-1}\theta}v)<a$ for some $\theta$, so $\{F<a\}\subset S^1\cdot\overline{\{\rho_0<a\}}\Subset\Tot(L^{-1})$. Thus $F$ is a psh exhaustion.

Over trivializing open sets $B_j\subset X$ with frames $e_j$, put
\[
 U_j(z,t)=F(e^{t/2}e_j^*(z)),\qquad V_j(z,\zeta)=F(e^{\zeta/2}e_j^*(z))=U_j(z,\operatorname{Re}\zeta).
\]
As $V_j$ is psh, for fixed $z$ the finite function $t\mapsto U_j(z,t)$ is convex and continuous. By the fiberwise submean inequality and $S^1$-invariance, $F(0_z)\le U_j(z,t)$. Upper semicontinuity at $0_z$ and exhaustiveness give
\[
 \lim_{t\to-\infty}U_j(z,t)=F(0_z),\qquad \lim_{t\to+\infty}U_j(z,t)=+\infty.
\]
Hence $t\mapsto U_j(z,t)$ is nondecreasing, and strictly increasing where $U_j(z,t)>F(0_z)$.

Choose $c>\sup_{z\in X}F(0_z)$. For every $z\in B_j$, there is a unique $\sigma_j(z)\in\R$ with $U_j(z,\sigma_j(z))=c$, obeying $U_j(z,t)<c\iff t<\sigma_j(z)$ (and likewise with $\le$). As $\{z:\sigma_j(z)>t\}=\{z:U_j(z,t)<c\}$ is open, $\sigma_j$ is lower semicontinuous. For any compact $K\subset B_j$, upper semicontinuity of $F$ and $F(0_z)<c$ give $r>0$ with $F(\lambda e_j^*(z))<c$ for $z\in K$, $|\lambda|\le r$. Since $\{F<c+1\}\Subset\Tot(L^{-1})$, there is $R>r$ with $F(\lambda e_j^*(z))\ge c+1$ for $z\in K$, $|\lambda|\ge R$. Hence
\[
 \log r^2\le\sigma_j(z)\le\log R^2 \qquad (z\in K).
\]

To see that $-\sigma_j$ is psh, let $\Delta=\{\zeta\in\C:|\zeta|<1\}$ and let $f$ be holomorphic from a neighborhood of $\overline\Delta$ into $B_j$. On $\partial\Delta$, $a(\xi)=\sigma_j(f(\xi))$ is bounded and lower semicontinuous, so the infimal convolutions
\[
 a_m(\xi)=\inf_{\eta\in\partial\Delta}\bigl(a(\eta)+m|\xi-\eta|\bigr)
\]
are continuous on $\partial\Delta$ and increase pointwise to $a$. Let $H_m\in C(\overline\Delta)$ be the harmonic extension of $a_m$ to $\Delta$, with $H_m=\operatorname{Re}g_m$ for $g_m\in\OO(\Delta)$. Then $q_m(\zeta)=F(e^{g_m(\zeta)/2}e_j^*(f(\zeta)))=U_j(f(\zeta),H_m(\zeta))$ is subharmonic on $\Delta$. For $\xi\in\partial\Delta$, upper semicontinuity of $U_j$ and $a_m(\xi)\le\sigma_j(f(\xi))$ give
\[
 \limsup_{\zeta\to\xi,\ \zeta\in\Delta}q_m(\zeta)
 \le U_j(f(\xi),a_m(\xi))\le c.
\]
By the maximum principle, $q_m\le c$ and hence $H_m\le\sigma_j\circ f$ on $\Delta$. Evaluating at $0$,
\[
 \sigma_j(f(0))\ge H_m(0)=\frac{1}{2\pi}\int_0^{2\pi} a_m(e^{\sqrt{-1}\theta})\,d\theta.
\]
Letting $m\to\infty$ by monotone convergence gives the submean inequality for $-\sigma_j$. Since $-\sigma_j$ is upper semicontinuous, it is psh. On overlaps $e_k=g_{jk}e_j$, $S^1$-invariance gives $U_k(z,t)=U_j(z,t-\log|g_{jk}(z)|^2)$, so $\sigma_k=\sigma_j+\log|g_{jk}|^2$. Thus $\psi_j=-\sigma_j$ defines a singular Hermitian metric $\|e_j\|_h^2=e^{-\psi_j}$ on $L$ with locally bounded psh weights.
\end{proof}

\begin{remark}[Pseudoeffectivity is insufficient]
\label{prop:psef-counterexample}
Take $X=\Bl_p\PP^2$ with exceptional curve $C\simeq\PP^1$, and set $L=\OO_X(C)$. Here $L$ is effective and hence pseudoeffective, yet $\Tot(L^{-1})$ admits no psh exhaustion. In fact, $L|_C\simeq N_{C/X}\simeq\OO_{\PP^1}(-1)$, so $N=\Tot(L^{-1}|_C)\simeq\Tot(\OO_{\PP^1}(1))$ is a closed noncompact submanifold of $\Tot(L^{-1})$. Any psh function $u$ on $N$ must be constant (possibly $-\infty$). To see why, note that $u$ takes a constant value $\gamma$ on the compact zero section. For every nonzero global section $s\in H^0(\PP^1,\OO_{\PP^1}(1))$, its graph $\Gamma_s\subset N$ is a compact curve, so $u$ is constant on $\Gamma_s$ as well. Since $s$ has a zero, $\Gamma_s$ intersects the zero section, forcing $u|_{\Gamma_s}\equiv\gamma$. Because $\OO_{\PP^1}(1)$ is globally generated, these graphs sweep across all of $N$, so $u\equiv\gamma$. If $\Tot(L^{-1})$ had a psh exhaustion, restricting it to $N$ would give a psh exhaustion of the noncompact manifold $N$, which is absurd.
\end{remark}

\subsection{Higher-rank bundles}
\label{subsec:vector-bundle-criterion}

Passing to $\OO(1)$ on the projectivized dual bundle reduces higher-rank vector bundles to the line-bundle criterion. To push an exhaustion down to $\Tot(E^*)$, we flatten it near the zero section.

\begin{corollary}[Vector-bundle criterion]
\label{cor:vector-bundle-criterion}
Let $E\to X$ be a holomorphic vector bundle of positive rank over a compact complex manifold. Set $P=\PP_{\mathrm{lines}}(E^*)$ and $H=\OO_P(1)$. For every regularity class
\[
 \mathcal R\in
 \{C^r:r\in\mathbb Z_{\ge0}\cup\{\infty\}\}
 \cup\{C^{k,\alpha}_{\mathrm{loc}}:
          k\in\mathbb Z_{\ge0},\ 0<\alpha\le1\},
\]
the following are equivalent:
\begin{enumerate}[label=\textup{(\roman*)},leftmargin=2.5em]
\item $\Tot(E^*)$ admits a psh exhaustion of class $\mathcal R$.
\item $H$ admits a semipositive Hermitian metric of class $\mathcal R$.
\end{enumerate}
\end{corollary}

\begin{proof}
Let $Z\subset\Tot(E^*)$ be the zero section. Viewing $\Tot(H^{-1})$ as the closed incidence submanifold of $P\times_X\Tot(E^*)$, the natural projection
\[
 b:\Tot(H^{-1})\longrightarrow\Tot(E^*),\qquad b(\ell,v)=v,
\]
is proper and surjective, collapses the zero section $b^{-1}(Z)\simeq P$ onto $Z$, and maps $\Tot(H^{-1})\setminus b^{-1}(Z)$ biholomorphically onto $\Tot(E^*)\setminus Z$ with inverse $j(v)=(\C v,v)$.

If $\rho$ is a psh exhaustion of class $\mathcal R$ on $\Tot(E^*)$, then $\rho\circ b$ is a psh exhaustion of class $\mathcal R$ on $\Tot(H^{-1})$, and Theorem~\ref{thm:regularity-criterion} applied to $H\to P$ gives \textup{(ii)}.

Conversely, given a semipositive metric $h$ of class $\mathcal R$ on $H$, Lemma~\ref{lem:norm} gives the class-$\mathcal R$ psh exhaustion $Q(\ell,v)=\|v\|_{h^{-1}}^2$ of $\Tot(H^{-1})$. Let $U$ be a relatively compact open neighborhood of $Z$ in $\Tot(E^*)$, and choose $c>\max\{0,\sup_{b^{-1}(\overline U)}Q\}$. Let $\chi:\R\to[0,\infty)$ be a smooth convex nondecreasing function such that $\chi=0$ on $(-\infty,c]$ and $\chi(t)\to+\infty$ as $t\to+\infty$. Define
\[
 \rho=
 \begin{cases}
  \chi\circ Q\circ j,&\text{on }\Tot(E^*)\setminus Z,\\
  0,&\text{on }Z.
 \end{cases}
\]
Since $Q<c$ on $b^{-1}(U)$, we have $\rho\equiv0$ on $U$. On $\Tot(E^*)\setminus Z$, $\rho$ is psh of class $\mathcal R$ by holomorphic pullback and composition with $\chi$. Hence $\rho$ is psh of class $\mathcal R$ on $\Tot(E^*)$. Moreover, $\rho\circ b=\chi\circ Q$ is an exhaustion of $\Tot(H^{-1})$, so $\{\rho\le a\}=b(\{\chi\circ Q\le a\})$ is compact for every $a\in\R$.
\end{proof}

\begin{remark}
For $\mathcal R=C^\omega$, the direction \textup{(i)}$\Rightarrow$\textup{(ii)} still goes through. The reverse proof does not work in $C^\omega$, because no nonconstant real analytic function can vanish on $(-\infty,c]$.
\end{remark}

\begin{corollary}
\label{cor:vector-bundle-bounded-weights}
With $E,P,H$ as in Corollary~\ref{cor:vector-bundle-criterion}, $\Tot(E^*)$ has a psh exhaustion if and only if $H$ carries a singular Hermitian metric with locally bounded psh weights.
\end{corollary}

\begin{proof}
Keep the proper map $b:\Tot(H^{-1})\to\Tot(E^*)$ from above. Pulling back a psh exhaustion $\rho$ of $\Tot(E^*)$ gives the psh exhaustion $\rho\circ b$ of $\Tot(H^{-1})$, so Proposition~\ref{prop:bounded-weight-criterion} gives the metric on $H$. In the other direction, the dual squared norm $Q$ from Proposition~\ref{prop:bounded-weight-criterion} is a nonnegative locally bounded psh exhaustion of $\Tot(H^{-1})$. By upper semicontinuity, $Q$ is bounded above on the compact set $b^{-1}(\overline U)$. Choosing $U,c,\chi$ just as in Corollary~\ref{cor:vector-bundle-criterion} and putting $\rho=\chi\circ Q\circ j$ off $Z$ and $\rho=0$ on $Z$, we get a psh function on $\Tot(E^*)$ with $\rho\circ b=\chi\circ Q$. Given $a\in\R$, pick $A$ so that $\chi(t)>a$ for $t\ge A$. Then $\{\rho<a\}\subset b(\overline{\{Q<A\}})$ is relatively compact, so $\rho$ is a psh exhaustion.
\end{proof}

\section{A non-K\"ahler modification over one point}\label{sec:nonkahler}

We prove Theorem~\ref{thm:nonkahler-threefold} in two steps. First, modifications over a compact set preserve $C^r$ and local H\"older psh exhaustions. Second, Hironaka's construction gives a non-K\"ahler modification of any smooth threefold over a single point inside the exceptional $\PP^2$.

\begin{proposition}\label{prop:compact-modification}
Let $f:X'\to X$ be a proper surjective holomorphic map of complex manifolds which is a biholomorphism from $X'\setminus f^{-1}(K)$ onto $X\setminus K$ for some compact subset $K\subset X$. For every class
\[
 \mathcal R\in
 \{C^r:r\in\mathbb Z_{\ge0}\cup\{\infty\}\}
 \cup\{C^{k,\alpha}_{\mathrm{loc}}:
          k\in\mathbb Z_{\ge0},\ 0<\alpha\le1\},
\]
$X'$ admits a psh exhaustion of class $\mathcal R$ if and only if $X$ does. When $\mathcal R=C^0$ or $C^\infty$, the same holds for reduced complex spaces.
\end{proposition}
\begin{proof}
If $u$ is a class-$\mathcal R$ psh exhaustion on $X$, then $u\circ f$ is one on $X'$, since $\{u\circ f\le a\}=f^{-1}(\{u\le a\})\Subset X'$ by properness.

Conversely, let $F$ be a class-$\mathcal R$ psh exhaustion on $X'$. Let $U$ be a relatively compact open neighborhood of $K$, and choose $c>\max_{f^{-1}(\overline U)}F$. Let $\chi:\R\to\R$ be a smooth convex nondecreasing function with $\chi|_{(-\infty,c]}=0$ and $\chi(t)\to+\infty$ as $t\to+\infty$. Let $j:X\setminus K\to X'\setminus f^{-1}(K)$ be the inverse of $f$, and define $G=\chi\circ F\circ j$ on $X\setminus K$ and $G=0$ on $K$. Then $G=0$ on $U$, and on $X\setminus K$ it is psh of class $\mathcal R$. Hence $G$ is psh of class $\mathcal R$ on $X$. Since $G\circ f=\chi\circ F$ is an exhaustion and $f$ is surjective, $\{G\le a\}=f(\{\chi\circ F\le a\})$ is compact for every $a\in\R$. The same argument applies to reduced complex spaces when $\mathcal R=C^0$ or $C^\infty$.
\end{proof}

Because a nonconstant real analytic function cannot vanish identically on $(-\infty,c]$, this cutoff argument does not cover $\mathcal R=C^\omega$.

\begin{proposition}\label{prop:point-modification}
For every point $x$ of a connected smooth complex threefold $X$, there exist a connected smooth non-K\"ahler threefold $N$ and a proper modification $\mu:N\to X$ that is biholomorphic over $X\setminus\{x\}$.
\end{proposition}
\begin{proof}
Let $b:W=\Bl_xX\to X$ be the blowup at $x$, with exceptional plane $E=b^{-1}(x)\simeq\PP^2$. Inside $E$, we perform Hironaka's opposite-order blowup (cf.\ \cite[\S6]{Barlet2015}). In homogeneous coordinates $[u:v:w]$ on $E$, take the smooth rational curves $A=\{w=0\}$ and $B=\{uv=w^2\}$, meeting transversely at $p=[1:0:0]$ and $q=[0:1:0]$. Set $W_p=W\setminus\{q\}$, $W_q=W\setminus\{p\}$, and $V=W\setminus\{p,q\}$. Form the iterated blowups
\[
 N_p=\Bl_{\widetilde{B\cap W_p}}\bigl(\Bl_{A\cap W_p}W_p\bigr),\qquad
 N_q=\Bl_{\widetilde{A\cap W_q}}\bigl(\Bl_{B\cap W_q}W_q\bigr),
\]
tildes denoting strict transforms, with projections $\nu_p:N_p\to W_p$ and $\nu_q:N_q\to W_q$.

At $p$, choose local coordinates $(z_1,z_2,z_3)$ with $E=\{z_3=0\}$, $A=\{z_2=z_3=0\}$, and $B=\{z_1=z_3=0\}$. In the blowup chart $(z_1,z_2,t)\mapsto(z_1,z_2,z_2t)$ of $\Bl_{A\cap W_p}W_p$, the strict transform of $B$ is the smooth curve $\{z_1=t=0\}$. Off $p$, the first blowup is an isomorphism near $B\cap W_p$. By symmetry at $q$, $N_p$ and $N_q$ are smooth threefolds, and $\nu_p,\nu_q$ are proper surjective holomorphic maps.

Over $V$, the curves $A_0=A\cap V$ and $B_0=B\cap V$ are disjoint. As blowups are local on the base, $O_p=\nu_p^{-1}(V)$ and $O_q=\nu_q^{-1}(V)$ both identify with $\Bl_{A_0}(V\setminus B_0)$ over $V\setminus B_0$ and with $\Bl_{B_0}(V\setminus A_0)$ over $V\setminus A_0$. Over $V\setminus(A_0\cup B_0)$ both identifications are the identity, so they patch to a biholomorphism $\phi:O_p\xrightarrow{\sim}O_q$ with $\nu_q\circ\phi=\nu_p$.

Set $N=(N_p\sqcup N_q)/\!\sim$ with $z\sim\phi(z)$ ($z\in O_p$). The inclusions $j_p:N_p\hookrightarrow N$ and $j_q:N_q\hookrightarrow N$ are open embeddings, and $\nu_p,\nu_q$ descend to $\nu:N\to W$ with $\nu^{-1}(W_p)=j_p(N_p)$ and $\nu^{-1}(W_q)=j_q(N_q)$. Points in distinct $\nu$-fibers separate in $W$, while points in the same fiber lie in one open set $j_k(N_k)$. Hence $N$ is Hausdorff and second countable, so $N$ is a smooth threefold. For any compact $K\subset W$, cover $K$ by finitely many compact sets $K_\ell$, each inside $W_p$ or $W_q$. Then $\nu^{-1}(K)=\bigcup_\ell j_{k(\ell)}(\nu_{k(\ell)}^{-1}(K_\ell))$ is compact, so $\nu$ is proper. Removing a point from a real $6$-manifold and blowing up smooth centers preserve connectedness, so $N_p,N_q,N$ are connected. Since all centers lie in $E$, $\mu=b\circ\nu:N\to X$ is a proper modification biholomorphic over $X\setminus\{x\}$.

We check $N$ is non-K\"ahler via Hironaka's curve relation \cite[Tag~08J1]{StacksHironaka}. Gluing the strict transform of the first exceptional divisor on $N_p$ to the second exceptional divisor on $N_q$ gives a compact analytic divisor $D_A=\overline{\nu^{-1}(A\setminus\{p,q\})}\subset N$ with $f_A:D_A\to A$. Swapping $A$ and $B$ gives $D_B=\overline{\nu^{-1}(B\setminus\{p,q\})}\subset N$ and $f_B:D_B\to B$.

Let $S=\{z_2=0\}$ be the exceptional divisor of $\Bl_{A\cap W_p}W_p\to W_p$ in the chart $(z_1,z_2,t)$, with fiber $F_p\simeq\PP^1$ over $p$. At $c=(0,0,0)\in F_p$, $\widetilde B=\{z_1=t=0\}$ cuts $S$ transversely. Blowing up $(z_1,t)$ fixes $z_2$ and restricts on the strict transform of $S$ to $\Bl_c S$. Thus $f_A^{-1}(p)$ splits into the strict transform $R_p$ of $F_p$ and the exceptional curve $T_p$ of $\Bl_c S$. In the chart $(r,z_2,t)\mapsto(z_1=rt,z_2,t)$,
\[
 D_A=\{z_2=0\},\qquad D_B=\{t=0\},\qquad R_p=\{r=z_2=0\},\qquad T_p=\{t=z_2=0\}.
\]
Here $f_A(r,t)=rt$ gives $f_A^*(p)=R_p+T_p$, while $f_B(r,z_2)=z_2$ and the $\PP^1$-fiber over $c$ is $T_p$, giving $f_B^*(p)=T_p$. Reversing the order at $q$ gives smooth rational curves $R_q,T_q$ with $f_B^*(q)=R_q+T_q$ and $f_A^*(q)=T_q$.

Let $\alpha,\beta\in H_2(N,\R)$ be the homology classes of general fibers of $f_A$ and $f_B$. As $A\simeq B\simeq\PP^1$, any two fibers of $f_A$ are linearly equivalent and hence homologous in $N$, and similarly for $f_B$. Thus
\[
 \alpha=[R_p]+[T_p]=[T_q],\qquad \beta=[T_p]=[R_q]+[T_q].
\]
Hence $[R_p]=\alpha-\beta$, $[R_q]=\beta-\alpha$, and
\begin{equation}\label{eq:hironaka-zero-cycle}
 [R_p]+[R_q]=0\quad\text{in }H_2(N,\R).
\end{equation}
If $\omega$ were a K\"ahler form on $N$, integrating $\omega$ against \eqref{eq:hironaka-zero-cycle} would give $\int_{R_p}\omega+\int_{R_q}\omega=0$, contradicting $\int_{R_p}\omega>0$ and $\int_{R_q}\omega>0$. Thus $N$ is non-K\"ahler.
\end{proof}

\begin{proof}[Proof of Theorem~\ref{thm:nonkahler-threefold}]
Proposition~\ref{prop:point-modification} applied to $M$ from Theorem~\ref{thm:main} at $x$ yields a non-K\"ahler threefold $N$ and a proper modification $\mu:N\to M$ that is biholomorphic over $M\setminus\{x\}$. By Proposition~\ref{prop:compact-modification} with $K=\{x\}$, $N$ admits a locally Lipschitz psh exhaustion but no $C^1$ psh exhaustion.
\end{proof}

\section{Regularization on normal surfaces}\label{sec:surfaces}
We treat smooth surfaces first, and then explain how to choose a smooth exhaustion on a resolution so that it descends to the normal surface below.

\subsection{Regularization on a smooth surface}
\label{subsec:intrinsic-surfaces}

\begin{theorem}\label{thm:smooth-surface-general}
Every connected smooth complex surface $X$ admitting a psh exhaustion also admits a smooth psh exhaustion.
\end{theorem}

Fix a smooth Hermitian form $\omega$ on $X$, and write $\mathcal L_\omega u=\Lambda_\omega\ddc u$ and $dV=\omega^2/2$. Any primitive real $(1,1)$-form $B$ on a surface has unitary eigenvalues $\lambda,-\lambda$, so we have
\begin{equation}\label{eq:surface-primitive-square}
 \Lambda_\omega B=0 \quad\Longrightarrow\quad
 B\wedge B=-|B|_\omega^2\,dV .
\end{equation}

\begin{lemma}\label{lem:surface-annuli}
Let $X$ be a connected noncompact smooth complex surface such that every compact subset lies in a connected smoothly bounded domain $W\Subset X$ whose boundary components each admit a pluriharmonic defining function on a two-sided neighborhood. Then $X$ admits a smooth psh exhaustion. If moreover $\partial W$ can always be chosen disjoint from a fixed closed subset $E\subset X$, then we can make the exhaustion pluriharmonic near $E$.
\end{lemma}

\begin{proof}
Each component of $X\setminus\overline W$ meets the outer collar of some component of $\partial W$, so there are finitely many such components. Let $W'$ be the interior of $\overline W$ united with all relatively compact components of $X\setminus\overline W$. Then $W'\Subset X$ is connected, $\partial W'\subset\partial W$, and $X\setminus\overline{W'}$ has no relatively compact components. Iterating along a compact exhaustion of $X$ gives domains $U_n\Subset U_{n+1}$ with $\bigcup_n U_n=X$, every component of $X\setminus\overline U_n$ having noncompact closure.

For each $S_n=\partial U_n$, take pairwise disjoint, locally finite collars (disjoint from $E$ when $S_n\cap E=\varnothing$) carrying pluriharmonic defining functions $r_n$, negative in $U_n$, with $dr_n\neq 0$ on $S_n$. For small $\epsilon_n>0$, let $S_n^\pm=\{r_n=\pm\epsilon_n\}$ bound
\[
 U_n^-\Subset U_n\Subset U_n^+\Subset U_{n+1}^-,\qquad \partial U_n^\pm=S_n^\pm.
\]
By collar isotopy, $U_n^\pm$ is diffeomorphic to $U_n$ in $X$, so every component of $X\setminus\overline{U_n^\pm}$ still has noncompact closure.

On $A_n=U_{n+1}^+\setminus\overline U_n^-$, solve the Dirichlet problem
\[
 \mathcal L_\omega h_n=0\quad\text{on }A_n,\qquad h_n|_{S_n^-}=0,\qquad h_n|_{S_{n+1}^+}=1.
\]
The closure of every component of $A_n$ meets both $S_n^-$ and $S_{n+1}^+$: from $x\in A_n$, a path in $U_{n+1}^+$ to $U_n^-$ first hits $S_n^-$, while a path in the noncompact component of $X\setminus\overline U_n^-$ leaving $\overline U_{n+1}^+$ first hits $S_{n+1}^+$. By the strong maximum principle, $0<h_n<1$ on $A_n$.

As in \cite[Lemma~1.1]{Weber2025}, $h_n$ is actually pluriharmonic. Indeed, on any boundary component $\iota:S\hookrightarrow\overline A_n$ with pluriharmonic defining function $r$, constancy of $h_n$ along $S$ implies $dh_n=b\,dr$ on $S$ for some smooth function $b$, whence $\iota^*d^ch_n=b\alpha$ with $\alpha=\iota^*d^cr$ closed ($d\alpha=\iota^*\ddc r=0$). Thus $\iota^*(d^ch_n\wedge\ddc h_n)=b\alpha\wedge d(b\alpha)=0$, and \eqref{eq:surface-primitive-square} together with Stokes' theorem gives
\[
 \int_{A_n}|\ddc h_n|_\omega^2\,dV
 =-\int_{A_n}(\ddc h_n)^2
 =-\int_{\partial A_n}d^ch_n\wedge\ddc h_n=0,
\]
so $\ddc h_n=0$.

Set $F_0=0$ on $\overline U_1^+$ and $b_1=-1$. Inductively, given $F_{n-1}$ and $b_n$, put $m_n=\min_{S_{n+1}^-}h_n>0$. As $\min_{S_n^+}h_n>0$ too, choose $a_n>0$ with $a_nm_n/2\ge 1$ and $F_n:=b_n+a_nh_n>F_{n-1}$ on $S_n^+$, and put $b_{n+1}=b_n+a_nm_n/2$. Then $F_1=-1<F_0$ on $S_1^-$, and $F_n\ge b_n+a_nm_n>b_{n+1}=F_{n+1}$ on $S_{n+1}^-$.

On each collar $U_n^+\setminus\overline U_n^-$, glue $F_{n-1}$ and $F_n$ by a smooth regularized maximum \cite{BlockiKolodziej2007} (convolving $|s-t|$ in $(s+t+|s-t|)/2$ with a smooth even probability density of small compact support). By the strict inequalities on $S_n^\pm$, for small support radius the glued smooth psh function $v$ equals $F_{n-1}$ near $S_n^-$ and $F_n$ near $S_n^+$. Since $v\ge b_n\ge b_1+n-1$ on $X\setminus U_n^+$, $v$ is an exhaustion. Outside the locally finite union of closed collars, $v$ agrees locally with some $F_n$; when the collars avoid $E$, $v$ is pluriharmonic near $E$.
\end{proof}

\begin{proof}[Proof of Theorem~\ref{thm:smooth-surface-general}]
If $X$ is compact, any constant function is a smooth psh exhaustion. Assume $X$ is noncompact. Replacing $\rho$ by $\max\{\rho,0\}$, we may assume that $\rho\ge 0$ is locally bounded.

\smallskip\noindent\emph{Separation.}
For any connected smoothly bounded domain $V\Subset X$, consider the convex set
\[
 \mathcal C_V=\left\{\frac{\ddc A}{dV}:
 A\in C^\infty_c(V,\Lambda^{1,1}_{\R}),\quad A\ge 0,\quad
 \int_V A\wedge\omega=1\right\}\subset C^0(\overline V,\R).
\]
If $0\in\overline{\mathcal C_V}$ for some $V$, we can take $A_j\in C^\infty_c(V,\Lambda^{1,1}_{\R})$ with $\|\ddc A_j/dV\|_\infty\to 0$. We extend $A_j$ by zero to $X$ and pass to a weak limit of a subsequence. This gives a positive $\ddc$-closed current $T$ supported in $K_0:=\overline V$ with $\int_X T\wedge\omega=1$. Otherwise, $0\notin\overline{\mathcal C_V}$ for every $V$. By the Hahn--Banach theorem, there is a signed measure $\mu$ on $\overline V$ separating $0$ from $\overline{\mathcal C_V}$. Define a distribution $v_0$ on $V$ by $\langle v_0,f\,dV\rangle=\int f\,d\mu$ for $f\in C^\infty_c(V)$. By homogeneity, there is $\eta>0$ such that
\[
 \langle\ddc v_0,A\rangle=\langle v_0,\ddc A\rangle\ge\eta\int_V A\wedge\omega
\]
for all $A\ge 0$. On a surface, this says that $\ddc v_0\ge\eta\omega$, so $v_0$ has a strictly psh representative on $V$.

\smallskip\noindent\emph{Case 1. A negative psh potential.}
Assume $0\in\overline{\mathcal C_V}$ for some $V$. Given a compact set $Q\subset X$, we choose a compact connected neighborhood $H$ of $Q\cup K_0$, take $c>\sup_H\rho+1$, and let $U$ be the component of $\{\rho<c\}$ containing $H$. Take a connected smoothly bounded domain $W\Subset X$ containing $K_1=\overline{\{\rho<c+1\}}$. Since $\rho$ is locally bounded, all its Lelong numbers vanish, so \cite[Theorem~2]{BlockiKolodziej2007} gives smooth functions $s_j\downarrow\rho$ near $\overline W$ with $\ddc s_j\ge-\delta_j\omega$ and $\delta_j\downarrow0$. Write $L=\mathcal L_\omega$ for brevity, solve $Lp=1$ on $W$ with $p|_{\partial W}=0$, and add a constant so that $p\ge 0$. Since $\Lambda_\omega\omega=2$, the functions $r_j=s_j+2\delta_jp$ satisfy $r_j\downarrow\rho$, $Lr_j\ge 0$, and $\ddc r_j\ge-\epsilon_j\omega$ with $\epsilon_j=C\delta_j\downarrow 0$.

Choose a cutoff $\xi\in C^\infty_c(W)$ with $0\le\xi\le 1$ and $\xi=1$ near $K_1$. Since $0\le r_j\le r_1$ and $Lr_j\ge 0$, integration by parts gives
\[
 \int_{K_1}|dr_j|^2\,dV\le C\int_W\xi L(r_j^2)\,dV
 =C\int_W r_j^2L^*\xi\,dV\le C'.
\]
Let $h_j=\sqrt{\epsilon_j}$. Since $r_j\ge\rho$, the set $\{c-2h_j<r_j<c-h_j\}\cap W$ lies inside $K_1$. By Sard's theorem and the coarea formula, there exists a regular value $c_j\in(c-2h_j,c-h_j)$ of $r_j$ such that
\[
 \int_{\{r_j=c_j\}\cap W}|dr_j|\,d\sigma\le C'/h_j.
\]
Passing to a subsequence with $c_j\uparrow c$, the open sets $\{r_j<c_j\}\cap W$ increase to $\{\rho<c\}$ and contain $H$ for large $j$. Let $U_j$ be the component of $\{r_j<c_j\}\cap W$ containing $H$. Since $\overline U_j\subset K_1\cap\{\rho<c\}$, we have $U_j\Subset U$ and $\bigcup_j U_j=U$.

Next, let $u_j$ solve the Dirichlet problem $Lu_j=\Lambda_\omega A_j$ on $U_j$ with $u_j|_{\partial U_j}=0$. Let $G_W$ be the positive Dirichlet Green kernel of $-L$ on $W$ with respect to $dV$. By the comparison principle,
\[
 0\le -u_j(x)\le\int_{K_0}G_W(x,y)\,\Lambda_\omega A_j(y)\,dV(y).
\]
We have $\int_W\Lambda_\omega A_j\,dV=\int_W A_j\wedge\omega=1$. By interior elliptic regularity, $G_W^*\xi(y)=\int_W G_W(x,y)\xi(x)\,dV(x)$ is bounded on $K_0$. Therefore $\|u_j\|_{L^1(U_j)}\le C$. On any compact subset $D\subset W\setminus K_0$, we also have a uniform bound $|u_j|\le C_D$ on $D\cap U_j$.

To estimate the normal derivative of $u_j$ along $\partial U_j$, let $d>0$ and let $D_0$ be a compact neighborhood of $K_0$ on which $\rho<c-3d$. Then $r_j<c-2d$ on $D_0$ for all large $j$. On $U_j\cap\{r_j>c-d\}$, the function $-u_j$ is $L$-harmonic, vanishes on $\partial U_j$, and is uniformly bounded on the inner boundary inside $K_1\setminus D_0^\circ$. Since $c_j-(c-d)>d/2$ for large $j$, comparing with the $L$-superharmonic barrier $C(c_j-r_j)$ gives
\[
 0\le -u_j\le C(c_j-r_j)\qquad \text{on }U_j\cap\{r_j>c-d\}.
\]
Along $\partial U_j$, write $du_j=b_j\,dr_j$. The barrier bound implies $|b_j|\le C$. Pulling back to $\partial U_j$, we have
\[
 d^cu_j\wedge\ddc u_j=b_j^2d^cr_j\wedge\ddc r_j.
\]
Here only the restriction of $\ddc r_j$ to the complex tangent line enters, and $0\le d^cr_j\wedge\omega\le C|dr_j|\,d\sigma$ in the outward orientation. By Stokes' theorem and the coarea bound for $c_j$,
\[
 \int_{U_j}(\ddc u_j)^2
 =\int_{\partial U_j}b_j^2\,d^cr_j\wedge\ddc r_j
 \ge-C\epsilon_j\int_{\partial U_j}|dr_j|\,d\sigma\ge-C'h_j.
\]
By the trace equation, $B_j=A_j-\ddc u_j$ is primitive. Just as in \cite[\S2]{Buchdahl1999}, identity \eqref{eq:surface-primitive-square} and integration by parts (using $A_j^2\ge 0$ and $\supp A_j\subset K_0\Subset U_j$) give
\begin{align*}
 \|B_j\|_{L^2(U_j)}^2
 &=-\int_{U_j}A_j^2+2\int_{U_j}u_j\,\ddc A_j-\int_{U_j}(\ddc u_j)^2\\
 &\le 2\|u_j\|_{L^1(U_j)}\|\ddc A_j/dV\|_\infty+C'h_j\longrightarrow 0.
\end{align*}
Extending $u_j$ by zero and taking a distributional subsequential limit $u$, we get $\ddc u=\lim_j(A_j-B_j)=T$ on $U$. Its psh representative satisfies $u\le 0$ and is pluriharmonic off $K_0$, and since $T\neq 0$, the maximum principle forces $u<0$ on $U$.

We claim that $u\to 0$ uniformly at $\partial U$. Let $x\in\partial U$, and take a coordinate ball around $x$ compactly contained in $W\setminus K_0$. Let $w_j=-u_j$ on $U_j$ and $w_j=0$ outside $U_j$. By the pasting lemma, $w_j$ is a nonnegative $L$-subsolution on this ball. We have $w_j\le C(c-\rho)_+$ on the ball. Indeed, on the outer collar we have $c_j-r_j\le c-\rho$, while on $U_j\cap\{r_j\le c-d\}$ we have $c-\rho\ge d$ and $w_j\le C$. Let $B_r$ be the Euclidean ball of radius $r$ centered at $x$. Since $\rho(x)\ge c$ for $x\in\partial U$, the submean inequality and upper semicontinuity of $\rho$ give, as $r\downarrow 0$,
\[
 \frac{1}{|B_r|}\int_{B_r}(c-\rho)_+\,dx
 \le\frac{1}{|B_r|}\int_{B_r}(\rho(x)-\rho)_+\,dx
 \le\sup_{B_r}\rho-\rho(x)\longrightarrow 0.
\]
By the interior sup-norm estimate for nonnegative $L$-subsolutions, we obtain uniformly in $j$ that
\[
 \sup_{B_{r/2}}w_j\le\frac{C}{|B_r|}\int_{B_r}w_j\,dx
 \le\frac{C'}{|B_r|}\int_{B_r}(c-\rho)_+\,dx\longrightarrow 0.
\]
Since $u$ is continuous on $B_{r/2}\cap U$ and is the distributional limit of $-w_j$, this bound passes to $-u$. Hence $u\to 0$ at $x$. Since $\partial U$ is compact, the convergence is uniform.

Because $\sup_H u<0$, there exists a regular value $s\in(\sup_H u,0)$ of $u|_{U\setminus K_0}$. The component of $\{u<s\}$ containing $H$ is relatively compact in $U$, and its boundary lies in $\{u=s\}\subset U\setminus K_0$ with pluriharmonic defining function $u-s$. By Lemma~\ref{lem:surface-annuli}, $X$ admits a smooth psh exhaustion.

\smallskip\noindent\emph{Case 2. Strongly pseudoconvex domains.}
Suppose $0\notin\overline{\mathcal C_V}$ for all $V$. By the separation step, every compact set has a neighborhood carrying a psh function $v_0$ with $\ddc v_0\ge\eta\omega$ ($\eta>0$). On a slightly smaller neighborhood, \cite[Proposition~3.7 and remark after Theorem~1.1]{Demailly1992Surface} provides a psh function $v$ with $\ddc v\ge\delta\omega$ ($\delta>0$) and analytic singularities
\begin{equation}\label{eq:case2-analytic-sing}
 v=\alpha\log\Bigl(\sum_k|f_k|^2\Bigr)+O(1)\qquad (\alpha>0,\ f_k\text{ holomorphic}).
\end{equation}
Thus $Z=\{v=-\infty\}$ is analytic, and $v$ is locally bounded on $X\setminus Z$.

\smallskip\noindent\emph{Step 1 (Local finiteness of compact curves).}
Let $H\subset X$ be compact. By the maximum principle on normalizations, $\rho$ is constant on every compact irreducible curve. Every compact curve meeting $H$ therefore lies in $D=\{\rho<1+\sup_H\rho\}\Subset X$. Take $v$ as in \eqref{eq:case2-analytic-sing} near $\overline D$. Any compact curve $C\subset D$ must lie in $Z$: otherwise the pullback of $v$ to the normalization of $C$ would be subharmonic and strictly subharmonic near a smooth point of $C\setminus Z$, impossible. Hence every such $C$ is an irreducible component of $Z$, leaving finitely many meeting $H$. Likewise, $\rho$ is constant on each connected component of the union of all compact curves, so each such component lies in a relatively compact sublevel of $\rho$ and is a finite union of compact curves.

Fix a connected compact set $Q\subset X$ and $a>\sup_Q\rho+3$. Adjoin to a compact connected neighborhood of $\overline{\{\rho<a+3\}}\cup Q$ every connected component of the union of compact curves meeting it. The enlarged set is compact, connected, and disjoint from the closed union of all remaining curves, so it lies in a connected smoothly bounded domain $W\Subset X$ whose closure meets no remaining compact curve. Thus
\[
 \partial W\text{ meets no compact curve},\qquad \rho\ge a+3\text{ near }\partial W.
\]

\smallskip\noindent\emph{Step 2 (Siu decomposition and positivity on curves).}
Take $v$ as in \eqref{eq:case2-analytic-sing} near $\overline W$, let $C_1,\ldots,C_N$ be the compact irreducible curves in $W$, and let $a_i>0$ be the Lelong number of $\ddc v$ along $C_i$ in Siu's decomposition \cite{Siu1974Surface}. Equip $\OO(C_i)$ with a smooth Hermitian metric of curvature $\Theta_i$ and canonical section $s_i$, so $\ddc\log\|s_i\|^2=[C_i]-\Theta_i$. Set $\theta=-\sum_i a_i\Theta_i$ and $\phi=v-\sum_i a_i\log\|s_i\|^2\in L^1_{\rm loc}$. Then
\begin{equation}\label{eq:case2-siu}
 S=\theta+\ddc\phi=\ddc v-\sum_i a_i[C_i]\ge 0.
\end{equation}
On $W\setminus\bigcup_i C_i$, $S=\ddc v\ge\delta\omega$; since $\omega$ charges no curve, $S\ge\delta\omega$ everywhere on $W$.

Near a general point of $C_i$, factoring the maximal common power of a local equation of $C_i$ out of the $f_k$ leaves a unit, so $\phi$ is locally bounded there. Let $\nu_i:\widetilde C_i\to C_i$ be the normalization. Writing $\theta=\ddc\tau$ locally and taking the psh representative of $\phi+\tau$, its pullback to $\widetilde C_i$ is subharmonic and $\not\equiv-\infty$, so $\mu_i=\nu_i^*\theta+\ddc(\phi\circ\nu_i)\ge 0$ is a positive measure. On a small disc in $C_{i,\rm reg}$, take $\kappa>0$ with $\kappa\ddc|z|^2\le\delta\omega$ and restrict $\phi+\tau-\kappa|z|^2$ to the disc. Then $\mu_i$ has positive mass on this disc, and Stokes' theorem on $\widetilde C_i$ gives
\begin{equation}\label{eq:case2-curve-pos}
 \int_{C_i}\theta=\int_{\widetilde C_i}\mu_i>0 \qquad (1\le i\le N).
\end{equation}

\smallskip\noindent\emph{Step 3 (Hahn--Banach separation).}
We claim there exists $F\in C^\infty(X,\R)$ with $\theta+\ddc F>0$ on $\overline W$. By Hahn--Banach separation between $\{\theta+\ddc F|_{\overline W}:F\in C^\infty(X,\R)\}$ and the open cone of positive definite continuous $(1,1)$-forms on $\overline W$, it suffices to show that every nonzero positive $\ddc$-closed $(1,1)$-current $R$ supported on $\overline W$ satisfies $\langle R,\theta\rangle>0$ (and no such $R$ exists if $N=0$).

Let $R$ be such a current. On any coordinate ball $B\Subset\{v>-\infty\}$ inside the domain of $v$, take a smooth $0\le\beta\le\delta\omega$ supported in $B$ and strictly positive on a smaller ball. For large $M$, $w=\max\{v,-M\}$ agrees with $v$ near $\supp\beta$, so $\ddc w\ge\beta$. Since $w$ is locally bounded, \cite[Theorem~2]{BlockiKolodziej2007} gives smooth $w_j$ near $\overline W$ with $\ddc w_j\ge\beta-\varepsilon_j\omega$ ($\varepsilon_j\downarrow 0$). Testing against $R$ via a cutoff equal to $1$ near $\overline W$,
\[
 0=\langle R,\ddc w_j\rangle\ge\langle R,\beta\rangle-\varepsilon_j\langle R,\omega\rangle.
\]
Hence $R=0$ on the smaller ball, so $\supp R\subset Z$. As $Z$ has locally finite $2$-dimensional Hausdorff measure, \cite[Theorem~4.6]{DinhLawrence2003Surface} implies $\supp R$ is a compact analytic curve with a weakly pluriharmonic density along it. On each normalized component, this density is bounded and harmonic off finitely many points, hence constant. Thus $R=\sum_i b_i[C_i]$ with $b_i\ge 0$. This rules out $N=0$, and \eqref{eq:case2-curve-pos} gives $\langle R,\theta\rangle=\sum_i b_i\int_{C_i}\theta>0$.

\smallskip\noindent\emph{Step 4 (Exhaustion by $1$-convex domains).}
With $F\in C^\infty(X,\R)$ from Step~3, set $g=F+\sum_i a_i\log\|s_i\|^2$. Off $\bigcup_i C_i$, $g$ is smooth and $\ddc g=\theta+\ddc F\ge m\omega$ on $\overline W$ ($m>0$). Moreover, $g$ is bounded above on $\overline W$, bounded near $\partial W$, and tends to $-\infty$ along each $C_i$. Fix $\varepsilon>0$ with $\varepsilon g\le 1$ on $\overline W$ and $\varepsilon g\ge -1$ near $\partial W$. Take smooth $s_j\downarrow\rho$ near $\overline W$ with $\ddc s_j\ge-\delta_j\omega$ ($\delta_j\downarrow 0$) as in Case~1. For large $j$, $\delta_j<\varepsilon m$ and $s_j<a-2$ on $Q$, so $s_j+\varepsilon g$ is smooth and strictly psh off the curves with
\[
 s_j+\varepsilon g<a-1\quad\text{on }Q,\qquad s_j+\varepsilon g\ge a+2\quad\text{near }\partial W.
\]
For a regular value $b\in(a-1,a+1)$, the component of $\{s_j+\varepsilon g<b\}$ containing $Q$ is relatively compact in $W$ with smooth strongly pseudoconvex boundary avoiding all curves, hence $1$-convex by \cite{Grauert1962}. Exhausting $X$ by an increasing sequence of such $1$-convex domains (each new $Q$ containing the previous closure and the next set in a compact exhaustion), \cite[Proposition~4.3]{Vajaitu2022} shows $X$ is holomorphically convex. Pulling back a smooth strictly psh exhaustion of its Stein Remmert reduction gives a smooth psh exhaustion of $X$.
\end{proof}

\subsection{Descent to a normal surface}
\label{subsec:normal-surface-descent}

Let $\pi:X\to Y$ be a good resolution of a normal surface $Y$, biholomorphic over $Y_{\rm reg}$, such that the reduced exceptional divisor has simple normal crossings. Since $Y$ is normal, we have $\pi_*\OO_X=\OO_Y$ and all fibers of $\pi$ are connected.

\begin{lemma}\label{lem:surface-fiber-descent}
Let $p\in Y_{\rm sing}$ and put $E=\pi^{-1}(p)_{\rm red}$. Whenever $v$ is pluriharmonic on a neighborhood of $E$, there exist an open neighborhood $B$ of $p$ and $g\in\OO_Y(B)$ such that $v=\operatorname{Re}(g\circ\pi)$ on $\pi^{-1}(B)$.
\end{lemma}

\begin{proof}
Since $v$ is harmonic on every compact irreducible component of $E$ and $E$ is connected, $v$ takes a constant real value $a$ along $E$. Cover $E$ by finitely many coordinate polydiscs $W_i$ meeting $E$ in either one disc or two intersecting discs, and write $v-a=\operatorname{Re}f_i$ with $f_i\in\OO(W_i)$. On each disc $f_i$ is purely imaginary and constant (matching at intersections), so subtracting this imaginary constant gives $f_i|_{E\cap W_i}=0$, cf.\ \cite[proof of Lemma~4.1]{MongodiSlodkowskiTomassini2018}.

On $W_i\cap W_j$, the difference $f_i-f_j$ is locally constant and vanishes near $E\cap W_i\cap W_j$. Take smaller polydiscs $W'_i\Subset W_i$ that still cover $E$. Then the closure of $\{f_i\neq f_j\}\cap W'_i\cap W'_j$ avoids $E$, and deleting these finitely many closed sets from $\bigcup_i W'_i$ leaves a neighborhood $N$ of $E$ where the $f_i$ patch to a single holomorphic function $f\in\OO(N)$. By properness of $\pi$, $B=Y\setminus\pi(X\setminus N)$ is an open neighborhood of $p$ with $\pi^{-1}(B)\subset N$. Since $\pi_*\OO_X=\OO_Y$, we have $a+f=g\circ\pi$ for some $g\in\OO_Y(B)$, and taking real parts finishes the proof.
\end{proof}

\begin{proof}[Proof of Theorem~\ref{thm:surface-introduction}]
The implication \textup{(iii)}$\Rightarrow$\textup{(i)} is immediate, and proper pullback yields \textup{(i)}$\Rightarrow$\textup{(ii)} for every resolution. Conversely, if $\sigma:X_0\to Y$ is a resolution carrying a psh exhaustion $u_0$, then $u_0$ is constant on each compact connected fiber of $\sigma$ and therefore descends to a function $\rho_Y$ on $Y$ with $u_0=\rho_Y\circ\sigma$. By \cite[Proposition~3.1(b)]{Vajaitu2022}, $\rho_Y$ is psh, and $\{\rho_Y<t\}=\sigma(\{u_0<t\})\Subset Y$ shows exhaustiveness; thus \textup{(ii)}$\Rightarrow$\textup{(i)}.

For \textup{(i)}$\Rightarrow$\textup{(iii)}, assume $Y$ is noncompact (otherwise a constant suffices), let $\rho_Y$ be a psh exhaustion of $Y$, and set $\rho=\max\{\rho_Y,0\}\circ\pi$ on the good resolution $\pi:X\to Y$.

Suppose first that $X$ is holomorphically convex. Since $\OO(X)=\pi^*\OO(Y)$, one has $\pi^{-1}(\widehat K_Y)=\widehat{\pi^{-1}(K)}_X$ for every compact $K\subset Y$, so $Y$ is holomorphically convex as well. Let $q:Y\to Z$ be its Remmert reduction. Properness of $q$ and discreteness of $Y_{\rm sing}$ imply that $A=q(Y_{\rm sing})$ is locally finite in the Stein space $Z$. Let $h$ be a smooth strictly psh exhaustion of $Z$, and choose pairwise disjoint, locally finite embedding neighborhoods around the points of $A$. In local ambient coordinates centered at a point of $A$, let $H$ be a smooth strictly psh extension of $h$. Subtracting the real part of a holomorphic polynomial $P$ of degree at most two gives
\[
 R(z)=H(z)-\operatorname{Re}P(z)
     =\sum_{j,k}H_{j\bar k}(0)z_j\bar z_k+o(|z|^2)
     \ge c|z|^2\qquad (|z|\le r)
\]
for some constants $c,r>0$. Fix $0<2\delta<cr^2$ and a smooth convex nondecreasing function $\chi\ge\mathrm{id}$ that is constant on $(-\infty,\delta]$ and equals the identity on $[2\delta,\infty)$. Set $\widetilde H=\operatorname{Re}P+\chi(R)$. Then $\widetilde H$ is psh because
\[
 \ddc\widetilde H=\chi'(R)\ddc H+
       \frac{\sqrt{-1}}{2\pi}\chi''(R)\,\partial R\wedge\bar\partial R\ge 0.
\]
Near $|z|=r$ we have $\widetilde H=H$, whereas near $0$ we have $\widetilde H=\operatorname{Re}P+\chi(0)$. Performing this local modification at each point of $A$ produces a smooth psh exhaustion $\widetilde h\ge h$ on $Z$, and $\psi=\widetilde h\circ q$ satisfies \textup{(iii)}.

Suppose now that $X$ is not holomorphically convex, so Case~1 of the proof of Theorem~\ref{thm:smooth-surface-general} applies. For any compact set $Q\subset X$, let $H,K_0,U,u$ be as in that proof: $Q\cup K_0\subset H\Subset U$, and $u<0$ is pluriharmonic on $U\setminus K_0$ with $u\to 0$ along $\partial U$. Because $\rho$ is constant on every connected fiber of $\pi$ and $U$ is a component of $\{\rho<c\}$, each fiber intersecting $U$ is contained in $U$. Discreteness of $Y_{\rm sing}$ implies that $P=\pi(U)\cap Y_{\rm sing}\subset\pi(\overline U)$ is finite, and by the maximum principle $u$ takes a constant value $\gamma_p\in[-\infty,0)$ on each fiber $\pi^{-1}(p)$ ($p\in P$). Choose a regular value $s\in(\sup_H u,0)\setminus\{\gamma_p:p\in P\}$ of $u|_{U\setminus K_0}$. The component of $\{u<s\}$ containing $H$ is relatively compact in $U$, has pluriharmonic boundary defining function $u-s$, and has boundary disjoint from $E=\pi^{-1}(Y_{\rm sing})$.

By Lemma~\ref{lem:surface-annuli}, $X$ admits a smooth psh exhaustion $v$ that is pluriharmonic near $E$. Define $\psi=v\circ\pi^{-1}$ on $Y_{\rm reg}$ and $\psi=\operatorname{Re}g_p$ near each $p\in Y_{\rm sing}$, where $g_p$ is supplied by Lemma~\ref{lem:surface-fiber-descent}; these definitions agree on overlaps because both pull back to $v$. Since each $g_p$ extends holomorphically in a local ambient embedding, $\psi$ is smooth and psh on $Y$, with compact sublevels $\{\psi\le t\}=\pi(\{v\le t\})$. Pulling $\psi$ back along any proper resolution yields a smooth psh exhaustion.
\end{proof}

Recall that a reduced complex space $Y$ is \emph{weakly normal} if every continuous function on an open subset $U\subset Y$ that is holomorphic on $U\cap Y_{\rm reg}$ is holomorphic on $U$ \cite[p.~27]{LeahyVitulli1981}.

\begin{proposition}\label{prop:weak-normal-surfaces}
Both implications \textup{(ii)}$\Rightarrow$\textup{(i)} and \textup{(i)}$\Rightarrow$\textup{(iii)} of Theorem~\ref{thm:surface-introduction} can fail on irreducible weakly normal surfaces with ordinary double crossings.
\end{proposition}

\begin{proof}
Take an irreducible rational projective cubic $B$ with one node $p$, and let $\nu:\PP^1\to B$ be its normalization with $\nu^{-1}(p)=\{a,b\}$. For $\lambda\in\C^*$, we construct the line bundle $L_\lambda\to B$ from $\PP^1\times\C$ by identifying $(a,w)$ with $(b,\lambda w)$ as in \cite[\S1.1.4]{Caporaso2009}. The quotient map $q_\lambda:\PP^1\times\C\to Y_\lambda=\Tot(L_\lambda)$ is finite and biholomorphic outside the fiber over $p$. Thus $q_\lambda$ is a resolution, and $|w|^2$ is a smooth psh exhaustion of $\PP^1\times\C$.

Note that $Y_\lambda$ is irreducible. In a local bundle chart near the fiber over $p$, we have $Y_\lambda=\{xy=0\}$ in coordinates $(x,y,w)$. Any continuous function $h$ on $Y_\lambda$ that is holomorphic on the regular locus restricts to functions on the two branches extending holomorphically across $\{x=y=0\}$ to $h_1(x,w)$ and $h_2(y,w)$, which agree on $\{x=y=0\}$ by continuity; hence $h_1(x,w)+h_2(y,w)-h_1(0,w)$ is a holomorphic ambient extension, establishing weak normality.

Take $\lambda=2$, and assume for contradiction that $Y_2$ admits a psh exhaustion $\rho$. By the maximum principle, $\rho\circ q_2$ is constant on every $\PP^1\times\{w\}$, so we may write $\rho(q_2(z,w))=f(w)$. The identification $q_2(a,w)=q_2(b,2w)$ forces $f(2w)=f(w)$. Fixing $z\notin\{a,b\}$, the points $q_2(z,2^n)$ escape every compact subset of the closed fiber over $\nu(z)$ while $\rho(q_2(z,2^n))=f(1)$ stays constant, contradicting exhaustiveness. Thus \textup{(ii)}$\not\Rightarrow$\textup{(i)}.

When $\lambda=1$, we just have $Y_1=B\times\C$, which carries the smooth psh exhaustion $|w|^2$. If some $\psi$ satisfied \textup{(iii)}, restricting $\psi$ to the closed singular line $\{p\}\times\C\simeq\C$ would give a harmonic exhaustion of $\C$. Such a function attains a global minimum and must be constant, so \textup{(i)}$\not\Rightarrow$\textup{(iii)}.
\end{proof}

\begin{remark}\label{rem:compact-singular-surfaces}
Let $Y$ be a connected reduced complex surface of pure dimension two whose singular locus $K$ is compact. Then conditions \textup{(i)}--\textup{(iii)} of Theorem~\ref{thm:surface-introduction} are equivalent, and $\psi$ in \textup{(iii)} can be chosen constant near $K$.

Indeed, it suffices to prove \textup{(ii)}$\Rightarrow$\textup{(iii)}. Factor the resolution through the normalization $\nu:Y^\nu\to Y$. If $Y$ is reducible, every irreducible component meets another component and therefore intersects $K$. By local finiteness of irreducible components and compactness of $K$, $Y$ has only finitely many components. Applying Theorem~\ref{thm:surface-introduction} on each component of $Y^\nu$, we obtain a smooth psh exhaustion $\varphi$ on their finite disjoint union. Since $\nu$ is finite, $\nu^{-1}(K)$ is compact. Choose $c\in\R$ such that $\nu^{-1}(K)\subset\{\varphi<c\}$, and let $\chi:\R\to\R$ be a smooth convex nondecreasing function vanishing on $(-\infty,c]$ with $\chi(t)\to+\infty$ as $t\to+\infty$. Let $V=Y\setminus\nu(\{\varphi\ge c\})$. Then $V$ is an open neighborhood of $K$ with $\chi\circ\varphi=0$ on $\nu^{-1}(V)$, while $\nu$ is biholomorphic over $Y\setminus K$. Therefore $\chi\circ\varphi=\psi\circ\nu$ defines a smooth psh exhaustion $\psi$ of $Y$ that vanishes on $V$.
\end{remark}

\section{Holomorphic convexity over Stein spaces}
\label{sec:curve-fibers}

All complex spaces in this section are assumed reduced, Hausdorff, and countable at infinity, and fibers (as well as their irreducible components) carry their reduced structures. We call a holomorphic map \emph{holomorphically convex} (resp., a \emph{Stein morphism}) if every point of the target has an open neighborhood whose preimage is holomorphically convex (resp., Stein).

\begin{theorem}[=Theorem~\ref{thm:fiber-introduction}]
\label{thm:fiber-convexity}
Let $X$ be a complex space admitting a psh exhaustion $\rho:X\to[-\infty,\infty)$, and let $F:X\to S$ be a holomorphic map to a Stein space. If every irreducible component of every reduced fiber of $F$ is either compact or Stein, then $X$ is holomorphically convex.
\end{theorem}

The proof rests on two auxiliary lemmas. We first show that holomorphic convexity of $F$ on an exhausting sequence of sublevels $X(c)=\{\rho<c\}$ suffices.

\begin{lemma}
\label{lem:sublevel-descent}
Let $X$ admit a psh exhaustion $\rho:X\to[-\infty,\infty)$ and let $F:X\to S$ be a holomorphic map to a Stein space. Suppose there exists a strictly increasing sequence $c_n\to\infty$ such that $F|_{X_n}:X_n\to S$ is a holomorphically convex map for every $n$, where $X_n=X(c_n)$. Then $X$ is holomorphically convex.
\end{lemma}

\begin{proof}
By the relative Remmert reduction theorem of Knorr--Schneider \cite{KnorrSchneider1971} (see also \cite[Theorem~3]{ColtoiuDiederichJoita2013}), each $F|_{X_n}$ factors as
\[
 X_n\xrightarrow{q_n}Y_n\xrightarrow{g_n}S,
\]
where $q_n$ is proper and surjective with connected fibers, $(q_n)_*\OO_{X_n}=\OO_{Y_n}$, and $g_n$ is a Stein morphism.

Let $n<m$. By the maximum principle, $\rho$ is constant on every compact connected fiber of $q_m$. Hence $X_n$ is $q_m$-saturated. By \cite[Proposition~3.1]{Vajaitu2022}, $\rho|_{X_m}$ descends to a psh function $\rho_m$ on $Y_m$. Therefore $V_{n,m}:=q_m(X_n)=\{\rho_m<c_n\}$ is open in $Y_m$, and $q_m|_{X_n}:X_n\to V_{n,m}$ is proper. Let $B\subset S$ be an open subset such that $g_m^{-1}(B)$ is Stein. By \cite[Proposition~4.4]{Vajaitu2022}, the sublevel
\[
 V_{n,m}\cap g_m^{-1}(B)=\{y\in g_m^{-1}(B):\rho_m(y)<c_n\}
\]
is holomorphically convex. Since it is an open subset of a Stein space, it is also holomorphically separable, and hence Stein. Therefore $g_m|_{V_{n,m}}$ is a Stein morphism. By uniqueness of the relative Remmert reduction, we obtain canonical open embeddings $Y_n\simeq V_{n,m}\subset Y_m$ that are compatible on triples.

Let $Y=\bigcup_n Y_n$ be the increasing union along these embeddings. Since any two points of $Y$ lie in some $Y_n$, $Y$ is Hausdorff and countable at infinity. The maps $q_n$ and $g_n$ patch to holomorphic maps $q:X\to Y$ and $g:Y\to S$ with $F=g\circ q$. Since $q^{-1}(Y_n)=X_n$ and every compact subset of $Y$ is contained in some $Y_n$, $q$ is proper and surjective with connected fibers and $q_*\OO_X=\OO_Y$.

By \cite[Proposition~3.1]{Vajaitu2022}, we have $\rho=\bar\rho\circ q$ for a psh function $\bar\rho$ on $Y$. For every $t\in\R$, $\{\bar\rho<t\}=q(X(t))\subset q(\overline{X(t)})$ is relatively compact, so $\bar\rho$ is exhaustive. Each reduced fiber $Y_s=g^{-1}(s)_{\mathrm{red}}$ is the increasing union of the Stein open subspaces $(Y_n)_s$ and admits the psh exhaustion $\bar\rho|_{Y_s}$. By the first assertion of \cite[Proposition~4.2]{Vajaitu2022}, $Y_s$ is Stein. The second assertion of that proposition then shows that $Y$ itself is Stein, so $q$ is the Remmert reduction of $X$.
\end{proof}

\begin{lemma}
\label{lem:fiber-neighborhood}
Let $F:X\to S$ be a holomorphic map to a Stein space, and fix $s\in S$. Suppose every noncompact irreducible component of $F^{-1}(s)_{\mathrm{red}}$ is Stein, and every connected component of the union of its compact irreducible components is compact. Then for any compact $K\subset X$, we can find a Stein open neighborhood $B$ of $s$ and a holomorphically convex open subset $\Omega\subset F^{-1}(B)$ containing $K\cap F^{-1}(B)$ whose closure in $F^{-1}(B)$ maps properly to $B$.
\end{lemma}

\begin{proof}
Write $T_s$ for the union of the compact irreducible components of $F^{-1}(s)_{\mathrm{red}}$. By local finiteness, $T_s$ is a closed analytic subset of $X$ whose connected components form a locally finite family of compact sets. Let $A$ be the (finite, hence compact) union of those components meeting $K$. Since $T_s\setminus A$ is closed and disjoint from $K\cup A$, we may choose an open set $W\Subset X$ containing $K\cup A$ with $\overline W\cap(T_s\setminus A)=\varnothing$, so that $\partial W\cap T_s=\varnothing$.

If $\partial W\cap F^{-1}(s)=\varnothing$, pick a Stein neighborhood $B$ of $s$ disjoint from the compact set $F(\partial W)$; then $\Omega=W\cap F^{-1}(B)$ is both open and closed in $F^{-1}(B)$ and maps properly to $B$, proving the lemma in this case.

Otherwise, let $Z_s$ be the union of the noncompact irreducible components of $F^{-1}(s)_{\mathrm{red}}$. Then $Z_s$ is a closed analytic subspace, Stein by the corollary after \cite[Theorem~1, p.~327]{Narasimhan1962}, so Siu's theorem \cite{Siu1976} provides a Stein open neighborhood $N$ of $Z_s$ in $X$. Since $\partial W\cap F^{-1}(s)\subset N$, we can pick a relatively compact Stein neighborhood $B$ of $s$ disjoint from $F(\partial W\setminus N)$, ensuring $L:=\partial W\cap F^{-1}(\overline B)\subset N$.

Choose a continuous strictly psh exhaustion $\psi$ of $N$ and real numbers $a<b$ with $a>\sup_L\psi$. Putting $M=F^{-1}(B)$ and $V=M\cap(W\cup N)$, define $h$ on $V$ by $h(x)=a$ for $x\in W$ and $h(x)=\max\{a,\psi(x)\}$ for $x\notin W$. Since $\psi<a$ near $\partial W\cap M$, these two expressions match near the boundary of $W$, making $h$ continuous and psh on $V$. We now put
\[
 \Omega=\{x\in V:h(x)<b\}=M\cap\bigl(W\cup\{x\in N:\psi(x)<b\}\bigr),
\]
so we have $K\cap M\subset\Omega$. Write $Q=\overline W\cup\{x\in N:\psi(x)\le b\}$, which is compact in $X$. Then $\overline\Omega^{\,M}\subset Q\cap M\subset V$, and for any compact subset $H\subset B$ the intersection $\overline\Omega^{\,M}\cap F^{-1}(H)$ is closed in the compact set $Q\cap F^{-1}(H)$. Hence $F:\overline\Omega^{\,M}\to B$ is proper.

Take a nonnegative continuous psh exhaustion $\sigma_B$ of $B$, and consider $\eta=\max\{(b-h)^{-1},\,\sigma_B\circ F\}$ on $\Omega$. Then $\eta$ is continuous and psh. For any $r>0$, its sublevel $\{\eta\le r\}$ is the closed subset $\{x\in Q\cap F^{-1}(\{\sigma_B\le r\}):h(x)\le b-r^{-1}\}$ of a compact subset of $V$, and it lies in $\Omega$. Thus $\eta$ is a continuous psh exhaustion of $\Omega$.

Note that $\partial W\cap M\subset\{\psi<a\}\subset\Omega$, which forces $\partial_M\Omega\subset N\cap M\cap\{\psi=b\}$. Since each $N\cap F^{-1}(u)$ ($u\in B$) is closed in the Stein space $N$, it is Stein. By \cite[Corollary~2.5]{VijituForum2022} applied to $\Omega\subset M$, $\Omega$ is holomorphically convex.
\end{proof}

\begin{proof}[Proof of Theorem~\ref{thm:fiber-convexity}]
Replace $\rho$ by $\max\{\rho,0\}$ so that $\rho$ is finite and nonnegative. Fix $s\in S$ and let $T_s$ be the union of the compact irreducible components of $F^{-1}(s)_{\mathrm{red}}$. By the maximum principle, $\rho$ is constant on each compact irreducible component and therefore constant on every connected component $A$ of $T_s$. As $A$ is closed in $X$ and sits inside some $X(t)\Subset X$, it is compact.

Fix $\lambda\in\R$ and apply Lemma~\ref{lem:fiber-neighborhood} with $K=\overline{X(\lambda)}$. Each $s\in S$ then has a Stein neighborhood $B$ and a holomorphically convex open set $\Omega\subset F^{-1}(B)$ containing $X(\lambda)\cap F^{-1}(B)$. By \cite[Proposition~4.4]{Vajaitu2022}, the sublevel $\{x\in\Omega:\rho(x)<\lambda\}=X(\lambda)\cap F^{-1}(B)$ is holomorphically convex, so $F|_{X(\lambda)}:X(\lambda)\to S$ is a holomorphically convex map for every $\lambda$. Lemma~\ref{lem:sublevel-descent} now yields the theorem.
\end{proof}

Note that Theorem~\ref{thm:fiber-convexity} requires no purity assumption on $X$ and allows arbitrary discontinuities as well as the value $-\infty$ in $\rho$. When $X$ is finite-dimensional, if $r:X\to Z$ is its Remmert reduction, Narasimhan's embedding theorem \cite[Theorem~5]{Narasimhan1960} provides a proper holomorphic map $G:Z\to\C^N$, and $\|G\circ r\|^2$ is a smooth psh exhaustion of $X$. Notice also that we only build continuous psh exhaustions on the auxiliary domains $\Omega$ of Lemma~\ref{lem:fiber-neighborhood}, never claiming that $(\lambda-\rho)^{-1}$ exhausts $X(\lambda)$.

\begin{remark}
Theorem~\ref{thm:fiber-convexity} remains true even if the Stein space $S$ is non-reduced: since $X$ is reduced, $F$ factors uniquely through the reduced Stein space $S_{\mathrm{red}}$ with the same fibers.
\end{remark}

As a first consequence, we obtain a fiber-dimension criterion in the spirit of Ohsawa's surface theorem, from which V\^{\i}j\^{\i}itu's rank criterion follows directly.

\begin{corollary}\label{cor:curve-fiber-convexity}
Let $X$ be a pure $n$-dimensional complex space ($n\ge 2$) admitting a psh exhaustion. Assume there exist a holomorphic map $F:X\to\C^{n-1}$, a compact subset $K_0\subset X$, and a closed analytic subset $E\subset X$ whose connected components are all compact, such that $\dim_x F^{-1}(F(x))\le 1$ for every $x\in X\setminus(K_0\cup E)$. Then $X$ is holomorphically convex.
\end{corollary}

\begin{proof}
Since each fiber is defined by $n-1$ holomorphic functions on a pure $n$-dimensional space, every irreducible component of a nonempty fiber has dimension at least $1$. Let $C$ be an irreducible fiber component with $\dim C>1$. By hypothesis, we have $C\subset K_0\cup E$. If $C\subset E$, then $C$ lies in a compact connected component of $E$ and is compact. Otherwise, $C\cap E$ is a proper analytic subset of $C$, so $C\setminus E$ is dense in $C$. Since $C\setminus E\subset K_0$ and $K_0$ is closed, we get $C\subset K_0$, so $C$ is again compact. All remaining noncompact components are curves and hence Stein \cite[p.~327]{Narasimhan1962}. Therefore Theorem~\ref{thm:fiber-convexity} applies.
\end{proof}

We now extend \cite[Theorem~1.1]{VijituForum2022} to arbitrary psh exhaustions. For a smooth point $x$ of a pure $n$-dimensional space $X$, we denote $\mathcal H_x=\{y\in X:f(y)=f(x)\text{ for all }f\in\OO(X)\}$ and $\operatorname{rank}_x\OO(X)=n-\dim_x\mathcal H_x$.

\begin{corollary}[Extension of V\^{\i}j\^{\i}itu's rank criterion]
\label{cor:curve-rank-recovery}
Let $X$ be a pure $n$-dimensional complex space ($n\ge 2$) admitting a psh exhaustion. Suppose every connected component of $X_{\mathrm{sing}}$ is compact. Assume also that $\operatorname{rank}_x\OO(X)=n-1$ for every $x\in X_{\mathrm{reg}}\setminus K$, where $K\subset X$ is compact. Then $X$ is holomorphically convex.
\end{corollary}

\begin{proof}
Let $\Omega=X_{\mathrm{reg}}\setminus K$. If $\Omega=\varnothing$, then density of $X_{\mathrm{reg}}$ implies $X\subset K$, so $X$ is compact and the claim holds. Suppose $\Omega\neq\varnothing$. The restriction map $r:\OO(X)\to\OO(\Omega)$ has closed kernel. Hence $\mathcal A=\OO(X)/\ker r$ is a Fr\'echet space mapping continuously into $\OO(\Omega)$, with the same common level germs on $\Omega$ as $\OO(X)$. In particular, $\operatorname{rank}_x\mathcal A=n-1$ on $\Omega$. By \cite[Theorem~3.1]{VijituForum2022}, there exist $a_1,\ldots,a_{n-1}\in\mathcal A$ such that $(a_1,\ldots,a_{n-1}):\Omega\to\C^{n-1}$ has pure $1$-dimensional nonempty fibers. Choosing lifts $f_1,\ldots,f_{n-1}\in\OO(X)$ and setting $F=(f_1,\ldots,f_{n-1}):X\to\C^{n-1}$, we get $\dim_x F^{-1}(F(x))=1$ on the open set $\Omega$. Applying Corollary~\ref{cor:curve-fiber-convexity} with $K_0=K$ and $E=X_{\mathrm{sing}}$ finishes the proof.
\end{proof}

\begin{remark}\label{rem:curve-singular-example}
Two product spaces show how Theorem~\ref{thm:fiber-convexity} goes beyond Corollaries~\ref{cor:curve-rank-recovery} and~\ref{cor:curve-fiber-convexity}.

First, let $C=\{[u:v:w]\in\PP^2:v^2w=u^2(u+w)\}$ be the irreducible projective nodal cubic with node $p=[0:0:1]$. Set $X=C\times\C^2$, $F=\operatorname{pr}_2$, and $\rho(c,z)=\|z\|^2$. Since every fiber of $F$ is compact, Theorem~\ref{thm:fiber-convexity} applies. Every $f\in\OO(X)$ is constant on fibers and descends to $\C^2$. Thus $\OO(X)=F^*\OO(\C^2)$, and $\operatorname{rank}_x\OO(X)=2$ on $X_{\mathrm{reg}}$. On the other hand, $X_{\mathrm{sing}}=\{p\}\times\C^2$ is connected and noncompact. Hence the singular-locus hypothesis of \cite[Theorem~1.1]{VijituForum2022} fails, even though its rank condition holds.

Second, let $X=\PP^2\times\C$ with $F=\operatorname{pr}_2$ and $\rho(p,z)=|z|^2$. Theorem~\ref{thm:fiber-convexity} applies to $X$ as well. Any holomorphic map $G:X\to\C^2$ is constant along each $\PP^2\times\{z\}$, so $\dim_x G^{-1}(G(x))\ge 2$ everywhere. Therefore Corollary~\ref{cor:curve-fiber-convexity} would require $X=K_0\cup E$. This is impossible: if $E\subsetneq X$, then $X\setminus E$ is dense and we get $X\subset K_0$, while if $E=X$, then $E$ is connected and noncompact. Furthermore, $\operatorname{rank}_x\OO(X)=1$, so \cite[Theorem~1.1]{VijituForum2022} does not apply either. Both products are holomorphically convex because $\operatorname{pr}_2$ is proper, which shows that the hypotheses genuinely differ.
\end{remark}

\begin{corollary}\label{cor:curve-contraction}
Under the assumptions of Theorem~\ref{thm:fiber-convexity}, let $q:X\to Z$ be the Remmert reduction. Then $F$ factors through a holomorphic map $\widetilde F:Z\to S$ ($F=\widetilde F\circ q$) in the commutative diagram
\[
\begin{tikzcd}[column sep=large,row sep=large]
 X \arrow[r,"q"] \arrow[dr,"F"'] & Z \arrow[d,"\widetilde F"] \\
 & S
\end{tikzcd}
\]
The positive-dimensional reduced fibers of $q$ are exactly the maximal connected unions of positive-dimensional compact irreducible components in a single fiber of $F$, and every such union is finite.
\end{corollary}
\begin{proof}
Since $S$ is Stein, the universal property of $q$ gives $\widetilde F:Z\to S$ with $F=\widetilde F\circ q$. Thus every $q$-fiber is contained in an $F$-fiber. Since $Z$ is Stein, $q$ contracts every compact irreducible analytic subset of $X$ to a point.

Let $T$ be a connected union of positive-dimensional compact irreducible components of a fixed $F$-fiber. By local finiteness and connectedness, we can join any two components of $T$ by a finite chain of intersecting components. Hence $q(T)$ is a single point, so $T$ lies in a single compact $q$-fiber $Q$, which can meet only finitely many irreducible components of the $F$-fiber; thus $T$ is a finite union.

Conversely, let $Q$ be a positive-dimensional reduced $q$-fiber. It is compact and connected, and each irreducible component $A$ of $Q$ has positive dimension (a $0$-dimensional component would be isolated). Choose an irreducible component $C$ of the ambient $F$-fiber containing $A$. Because $C$ contains the positive-dimensional compact analytic set $A$, it cannot be Stein, hence must be compact. Since $q$ contracts $C$ and $C\cap Q\ne\varnothing$, we have $C\subset Q$, and maximality of $A$ gives $A=C$. Therefore $Q$ is itself a finite connected union of positive-dimensional compact irreducible components of the $F$-fiber. Combining both directions shows that the positive-dimensional $q$-fibers are exactly the maximal such connected unions.
\end{proof}

\newcommand{\etalchar}[1]{$^{#1}$}


\begin{thebibliography}{99}


\bibitem{Barlet2015}
D.~Barlet.
\newblock Some examples due to {H.~Hironaka}, 2015.
\newblock Preprint, [arXiv:1501.01129v2], Section~6.

\bibitem{BlockiKolodziej2007}
Z.~B{\l}ocki and S.~Ko{\l}odziej.
\newblock On regularization of plurisubharmonic functions on manifolds.
\newblock \emph{Proc. Amer. Math. Soc.}, 135(7):2089--2093, 2007.
\newblock [doi:\nolinkurl{10.1090/S0002-9939-07-08858-2}].

\bibitem{Buchdahl1999}
N.~Buchdahl.
\newblock On compact {K\"ahler} surfaces.
\newblock \emph{Ann. Inst. Fourier (Grenoble)}, 49(1):287--302, 1999.
\newblock [doi:\nolinkurl{10.5802/aif.1674}].

\bibitem{Caporaso2009}
L.~Caporaso.
\newblock Geometry of the theta divisor of a compactified jacobian.
\newblock \emph{J. Eur. Math. Soc.}, 11(6):1385--1427, 2009.
\newblock [doi:\nolinkurl{10.4171/JEMS/185}].






\bibitem{ColtoiuDiederichJoita2013}
M.~Col\c{t}oiu, K.~Diederich, and C.~Joi\c{t}a.
\newblock On complex spaces with prescribed singularities.
\newblock {\em Math. Res. Lett.}, 20(5):857--868, 2013.
\newblock
[doi:\nolinkurl{10.4310/MRL.2013.v20.n5.a4}].

\bibitem{DemaillyL2}
J.-P. Demailly.
\newblock Estimations $L^2$ pour l'op\'erateur $\barp$ d'un fibr\'e
vectoriel holomorphe semi-positif au-dessus d'une vari\'et\'e
k\"ahl\'erienne compl\`ete.
\newblock \emph{Ann. Sci. \'Ecole Norm. Sup. (4)}, 15(3):457--511, 1982.
\newblock [doi:\nolinkurl{10.24033/asens.1434}].

\bibitem{Demailly1982}
J.-P. Demailly.
\newblock \emph{Sur diff\'erents aspects de la positivit\'e en analyse complexe}.
\newblock Th\`ese de doctorat d'\'Etat, Universit\'e Pierre et Marie Curie
(Paris~VI), 1982.
\newblock [Thesis introduction].

\bibitem{Demailly1992Surface}
J.-P. Demailly, \emph{Regularization of closed positive currents and intersection theory}, J. Algebraic Geom. \textbf{1} (1992), 361--409.

\bibitem{DinhLawrence2003Surface}
T.-C. Dinh and M. G. Lawrence, \emph{Polynomial hulls and positive currents}, Ann. Fac. Sci. Toulouse Math. (6) \textbf{12} (2003), 317--334.


\bibitem{FilipTosatti2018}
S.~Filip and V.~Tosatti.
\newblock Smooth and rough positive currents.
\newblock {\em Annales de l'Institut Fourier}, 68(7):2981--2999, 2018.
\newblock [doi:\nolinkurl{10.5802/aif.3234}].


\bibitem{FornaessStensones1987}
J.~E. Forn\ae ss and B.~Stens\o nes.
\newblock \emph{Lectures on Counterexamples in Several Complex Variables}.
\newblock Mathematical Notes, vol.~33, Princeton University Press, Princeton, NJ, 1987.

\bibitem{Grauert1962}
Hans Grauert.
\newblock {{\"U}ber Modifikationen und exzeptionelle analytische Mengen}.
\newblock {\em Mathematische Annalen}, 146(4):331--368, 1962.
\newblock [doi:\nolinkurl{10.1007/BF01441136}].


\bibitem{KnorrSchneider1971}
K.~Knorr and M.~Schneider.
\newblock Relativexzeptionelle analytische Mengen.
\newblock {\em Math. Ann.}, 193:238--254, 1971.
\newblock
[doi:\nolinkurl{10.1007/BF02052395}].


\bibitem{Koike2021}
Takayuki Koike.
\newblock Linearization of transition functions of a semi-positive line bundle along a certain submanifold.
\newblock {\em Annales de l'Institut Fourier}, 71(5):2237--2271, 2021.
\newblock [doi:\nolinkurl{10.5802/aif.3439}].


\bibitem{LeahyVitulli1981}
J.~V. Leahy and M.~A. Vitulli.
\newblock Seminormal rings and weakly normal varieties.
\newblock \emph{Nagoya Math. J.}, 82:27--56, 1981.
\newblock [doi:\nolinkurl{10.1017/S0027763000019279}].

\bibitem{MongodiSlodkowskiTomassini2018}
S.~Mongodi, Z.~S{\l}odkowski, and G.~Tomassini.
\newblock Weakly complete complex surfaces.
\newblock \emph{Indiana Univ. Math. J.}, 67(2):899--935, 2018.
\newblock [doi:\nolinkurl{10.1512/iumj.2018.67.6306}].

\bibitem{Narasimhan1960}
R.~Narasimhan.
\newblock Imbedding of holomorphically complete complex spaces.
\newblock {\em American Journal of Mathematics},
82(4):917--934, 1960.
\newblock [https://doi.org/10.2307/2372949].

\bibitem{Narasimhan1962}
R.~Narasimhan.
\newblock A note on {Stein} spaces and their normalisations.
\newblock {\em Ann. Scuola Norm. Sup. Pisa Cl. Sci. (3)},
16(4):327--333, 1962.
\newblock [https://www.numdam.org/item/ASNSP\_1962\_3\_16\_4\_327\_0/].

\bibitem{Ohsawa1981}
T.~Ohsawa.
\newblock Weakly 1-complete manifold and {Levi} problem.
\newblock {\em Publ. Res. Inst. Math. Sci.}, 17(1):153--164, 1981.
\newblock [doi:\nolinkurl{10.2977/PRIMS/1195186709}].

\bibitem{Ohsawa2021}
T.~Ohsawa.
\newblock {Nishino's} rigidity, locally pseudoconvex maps, and holomorphic motions.
\newblock {\em RIMS K\^oky\^uroku}, 2175:27--46, 2021.
\newblock [Kyoto University repository].
[Author text, Section~6].


\bibitem{Siu1974Surface}
Y.-T. Siu, \emph{Analyticity of sets associated to Lelong numbers and the extension of closed positive currents}, Invent. Math. \textbf{27} (1974), 53--156.

\bibitem{Siu1976}
Y.-T. Siu.
\newblock Every Stein subvariety admits a Stein neighborhood.
\newblock {\em Invent. Math.}, 38(1):89--100, 1976.
\newblock
[doi:\nolinkurl{10.1007/BF01390170}].

\bibitem{StacksHironaka}
{The Stacks Project Authors}.
\newblock The {Stacks} project.
\newblock Lemma~110.67.1, Tag~08J1, ``Being projective is not local on the base.'' [https://stacks.math.columbia.edu/tag/08J1].



\bibitem{Vajaitu2022}
V.~V{\^\i}j{\^\i}itu.
\newblock Holomorphic convexity and pseudoconvex surfaces.
\newblock {\em Ann. Sc. Norm. Super. Pisa Cl. Sci. (5)}, 23(4):1659--1678, 2022.
\newblock [doi:\nolinkurl{10.2422/2036-2145.202011_018}]. [https://journals.sns.it/index.php/annaliscienze/article/view/5700].

\bibitem{VijituForum2022}
V.~V{\^\i}j{\^\i}itu.
\newblock Holomorphic convexity of pseudoconvex spaces in terms of the rank of structural sheaf.
\newblock {\em Forum Math.}, 34(2):455--468, 2022.
\newblock [doi:\nolinkurl{10.1515/forum-2021-0262}].

\bibitem{Wakabayashi1980}
I.~Wakabayashi, editor.
\newblock Collected problems around several complex variables (in Japanese).
\newblock {\em Sugaku}, 32(2):161--187, 1980.
\newblock [doi:\nolinkurl{10.11429/sugaku1947.32.161}].
\newblock S.~Nakano's contribution: Section~I.1, Problem~1, p.~162.

\bibitem{Weber2025}
B.~Weber.
\newblock Pseudoconvex submanifolds in {K\"ahler} 4-manifolds.
\newblock \emph{Commun. Contemp. Math.}, vol.~27, no.~3, article~2450014, 2025.
\newblock [doi:\nolinkurl{10.1142/S0219199724500147}].

\bibitem{Wu2026}
X.~Wu.
\newblock Generalized {Ueda} obstruction classes and applications to non-semi-positivity of line bundles, 2026.
\newblock Preprint, [arXiv:2606.22821v1].

\bibitem{Zhang2025}
Yangyang Zhang.
\newblock On the non-semipositivity of a nef and big line bundle on {Grauert's} example, 2025.
\newblock [arXiv:2512.23446v1], submitted 29 December 2025.

\enlargethispage{\baselineskip}
\end{thebibliography}
\end{document}